\documentclass[10pt,twoside,reqno]{amsart}
\usepackage[margin=1in]{geometry}
\usepackage{amsmath,amssymb,amsthm,mathtools,mathrsfs,booktabs,array,graphicx}
\usepackage[colorlinks=true,urlcolor=blue,linkcolor=blue,citecolor=blue]{hyperref}
\allowdisplaybreaks
\numberwithin{equation}{section}
\newtheorem{theorem}{Theorem}[section]
\newtheorem{proposition}[theorem]{Proposition}
\newtheorem{lemma}[theorem]{Lemma}
\newtheorem{conjecture}[theorem]{Conjecture}
\newtheorem{corollary}[theorem]{Corollary}
\theoremstyle{remark}
\newcommand{\Z}{\mathbb Z}\newcommand{\N}{\mathbb Z_{\geq0}}
\newcommand{\g}{\mathfrak g}\newcommand{\h}{\mathfrak h}
\newcommand{\Tr}{\operatorname{Tr}}\newcommand{\ch}{\operatorname{ch}}
\newcommand{\sch}{\operatorname{sch}}\newcommand{\CT}{\operatorname{CT}}
\newcommand{\Com}{\operatorname{Com}}\newcommand{\Vir}{\mathrm{Vir}}
\newcommand{\spg}{\mathfrak{sp}}\newcommand{\sog}{\mathfrak{so}}
\newcommand{\slg}{\mathfrak{sl}}\newcommand{\ospg}{\mathfrak{osp}}
\newcommand{\norm}[1]{\lVert#1\rVert}
\newcommand{\gr}{\operatorname{gr}}

\hypersetup{bookmarksdepth=2,pdftitle={Nahm sums and principal subspaces: parafermion twining characters}}
\makeatletter
\renewcommand{\l@section}{\@tocline{1}{1pt}{0pt}{}{\bfseries}}
\renewcommand{\l@subsection}{\@tocline{2}{0pt}{1.5em}{3em}{}}
\makeatother
\title[Nahm sums and principal subspaces II]{Nahm sums and principal subspaces:\\
parafermion twining characters}
\author{Antun Milas}
\address{Max Planck Institute for Mathematics, Vivatsgasse 7, 53111 Bonn, Germany}
\address{{\em Permanent address:} Department of Mathematics and Statistics, SUNY-Albany, Albany NY 12222, USA}
\begin{document}
\begin{abstract}
For a simply laced simple Lie algebra $\mathfrak g$ we compare
the level-$k$ principal subspace character at $q^2$ with the
Chevalley twining trace on $K(\mathfrak g,2k+1)$. We prove equality
in type $A$ at all positive integral levels and in every simply
laced type at level one. At affine level three the charged
parafermion space degenerates equivariantly to a generalized
principal subspace. The involution interchanges two sets of
generators, which accounts for the substitution $q\mapsto q^2$.
We relate these traces to the realizations of Part~I and prove
congruence modularity in type $E_7$ by expressing the principal
character as a sum of two lattice orbifold characters. At higher
levels in types $D$ and $E$ we evaluate the affine traces and
prove the vanishing of all odd coefficients.
\end{abstract}
\maketitle

\section{Introduction}\label{sec:introduction}

For a simple Lie algebra $\g$ of simply laced type $X$, let
$H_{X,k}(q)$ be the homogeneous character of the vacuum principal
subspace in $L_k(\g)$. Part~I \cite{Notes} asks which vertex algebras
and modules realize the normalized series at level one. Its answers
depend on $X$. For instance, $\mathcal M_{E_6}$ is a Ramond module
for a minimal $\mathcal W$-algebra of type $F_4$, while the two
families in type $D$ give supercharacters.

In the present paper we relate the principal subspace of
$L_k(\g)$ to the parafermion algebra $K(\g,2k+1)$ associated
with the same simple Lie algebra $\g$, but at a different
affine level. We compare the principal subspace
at level $k$ with the action of the Chevalley involution on the
parafermion algebra at level $2k+1$. At $k=1$ a single construction
works for every simply laced type. It explains the change of variable
$q\mapsto q^2$ and supplies the proof of the $E_7$ identity announced
in Part~I \cite[(1.18)]{Notes}.

The representation-theoretic study of the Rogers--Ramanujan
identities goes back to Lepowsky and Milne \cite{LM} and
the fundamental work of Lepowsky and Wilson
\cite{LW82,LW84,LW85}, who obtained the first Lie-theoretic
proof of these identities using level-three standard
$\widehat{\slg}_2$-modules and the principal Heisenberg
subalgebra. A different interpretation was given by Feigin
and Stoyanovsky \cite{FS}, who introduced principal subspaces
and realized the Rogers--Ramanujan series as their graded
dimensions at level one. For further developments of the
theory of principal subspaces, see
\cite{GeorgievI,CapLM1,CLM,BK}.

For a simply laced root system $X_r$ with Cartan matrix
$C=C_{X_r}$, the level-one series is
\begin{equation}\label{intro:level-one-nahm}
 H_{X_r}(q)=\sum_{\mathbf n\in\N^r}
       \frac{q^{\frac12\mathbf n^TC\mathbf n}}
            {\prod_{i=1}^r(q;q)_{n_i}}.
\end{equation}
Here $q=e^{2\pi i\tau}$,
$(q;q)_m=\prod_{j=1}^m(1-q^j)$, and $(q;q)_0=1$.
For the simple Lie algebra $\g$ of type $X_r$, this is the
homogeneous character of the full Feigin--Stoyanovsky principal
subspace of $L_1(\g)$. We use $H_{\g}$ and $H_{X_r}$
interchangeably. The formal definitions and grading conventions
are collected in Section~\ref{sec:preliminaries}.

Motivated in part by the work of Lepowsky and Wilson,
and more directly by the work of Feingold and the author
\cite{FM}, we take as our starting point the observation
that the Rogers--Ramanujan series also occur as twining
characters of the three-state Potts model. Recall that the Potts vertex operator algebra
is isomorphic to the parafermion algebra
\[
 K(\slg_2,3)=L(4/5,0)\oplus L(4/5,3).
\]
Its Chevalley
involution $\sigma$ acts by $+1$ and $-1$ on the two summands,
and \cite[(1.8)]{FM} gives
\begin{equation}\label{intro:eq:FM}
 \Tr_{K(\slg_2,3)}\sigma q^{L_0-1/30}
 =\chi_{1,1}^{5,6}(\tau)-\chi_{1,5}^{5,6}(\tau)
 =q^{-1/30}H_{A_1}(q^2).
\end{equation}
Here $H_{A_1}(q)=\sum_{m\geq0}q^{m^2}/(q;q)_m$ is a
Rogers--Ramanujan series and $\chi_{r,s}^{p,p'}$ denotes a
normalized Virasoro minimal model character, written
$\ch\Vir_{p,p'}^{r,s}$ in Part~I. This identity
expresses the principal character at level one as a twining
character at affine level three, with $q$ replaced by $q^2$.
The related twisted Potts characters and their connection with
the earlier Lepowsky--Wilson constructions are recalled in
Subsection~\ref{subsec:LW}.

A second motivation comes from the work of Adamovi\'c and the author
\cite[Section 4.2]{AMsp4}, where the generic parafermion orbifold
character is computed for $\slg_2$ and its extension to arbitrary
simple $\g$ is stated. The resulting twining trace agrees with
the generic principal subspace character after $q\mapsto q^2$.
The finite level question is whether this agreement persists
when the integrability relations are imposed. The generic
calculation and its relation to increasing positive integral
levels are treated in Section~\ref{sec:heisenberg}.

For a positive integer $k$, the principal subspace character of
$L_k(\g)$ is the Nahm sum
\begin{equation}\label{eq:nahm}
 H_{X_r,k}(q)=\sum_{\mathbf m\in\N^{rk}}
 \frac{q^{\frac12\sum_{i,j=1}^r\sum_{a,b=1}^k
 C_{ij}\min(a,b)m_{i,a}m_{j,b}}}
 {\prod_{i=1}^r\prod_{a=1}^k(q;q)_{m_{i,a}}}.
\end{equation}
This is the simply laced specialization of \cite[(12.1)]{Notes}.
Its Nahm matrix is $C\otimes M_k$, where
$(M_k)_{ab}=\min(a,b)$, and $H_{X_r,1}=H_{X_r}$.
As above, we also write $H_{\g,k}$. The character formula is
established in \cite{FS,GeorgievI} for type $A$ and in
\cite[Theorem 7.1]{BK} for types $D,E$.
Let $K(\g,\ell)$ be the Cartan Heisenberg coset in
$L_\ell(\g)$, with its induced Chevalley involution $\sigma$.
We propose the following extension of \eqref{intro:eq:FM}.

\begin{conjecture}\label{conj:ADE-all-levels}
For every simple Lie algebra $\g$ of type $A,D$, or $E$ and
every positive integer $k$,
\begin{equation}\label{intro:eq:conjecture}
 H_{\g,k}(q^2)=\Tr_{K(\g,2k+1)}\sigma q^{L_0}.
\end{equation}
\end{conjecture}

The following theorem gives the results announced in
\cite[Subsection~1.11]{Notes}.

\begin{theorem}\label{thm:intro-comparison}
Conjecture~\ref{conj:ADE-all-levels} holds for type $A$ at every
positive integral level, and for every ADE type at level one.
\end{theorem}

Theorem~\ref{thm:Atrace} gives the type $A$ assertion by comparing
the bosonic formulas of \cite{FS,Stoyanovsky,WZ,CG} with the
twining Weyl--Kac formula. Corollary~\ref{E7:trace-lemma} gives
the level-one assertion by a different argument. At affine level
three we filter the charged parafermion space by the number of
generators in a product. In the associated graded algebra the
Chevalley involution interchanges two families of generators.
Only equal occupations in the two families contribute to the trace.
The sign on their lowest vector is positive, and the interchange
doubles the degree in the remaining symmetric polynomial factors.

In type $E_7$, combining this construction with an affine theta
evaluation gives
\begin{equation}\label{intro:E7-evaluation}
 q^{-1/4}H_{E_7}(q)
 =\frac{\Theta_{E_6}(q)+\Theta_{A_6}(q)}{2\eta(\tau)^6}
 =\ch V_{E_6}^{+}+\ch V_{A_6}^{-}.
\end{equation}
Here $\Theta_L(q)=\sum_{\lambda\in L}q^{(\lambda,\lambda)/2}$
and $V_L^\pm$ are
the eigenspaces of the standard lift of lattice negation. We obtain
the module $\mathcal M_{E_7}=V_{E_6}^{+}\oplus V_{A_6}^{-}$ for the
direct sum of the two fixed-point algebras. In type $D$ the uniform
finite reduction in Part~I \cite[Theorem~4.1 and Subsection~6.8]{Notes}
already gives a single theta formula for both parities. In Section~\ref{sec:Dlevelone}
we recover it by projecting a free fermion trace onto the affine
$\slg_2$ vacuum. For $E_6$ and $E_8$ we compare affine numerators
independently with the two character formulas of
\cite[Theorems~8.1 and~8.4]{Notes}. These comparisons also give
explicit numerators for use at higher levels.

To compare the two constructions, let $X$ be of type $A,D$ or $E$
and use the realizing pair $(\mathcal V_X,\mathcal M_X)$ of Part~I,
including the direct sum just described. Write $c_X$ for the
central charge of $\mathcal V_X$. On its module $\mathcal M_X$ let
$\iota_X$ be the identity for an ordinary character and $(-1)^F$
for a supercharacter. The normalized identities at level one give
\begin{equation}\label{intro:two-traces}
 \Tr_{\mathcal M_X}\!\left(\iota_X q^{2(L_0-c_X/24)}\right)
 =q^{-2\delta_X}H_X(q^2)
 =\Tr_{K(\g,3)}\!\left(\sigma q^{L_0-c_K/24}\right),
\end{equation}
where $\delta_X=c_{\rm eff}(\g,1)/24$ and $c_K=48\delta_X$
by Subsection~\ref{subsec:ADE-growth}. In the $E_6$ example,
$c_X=18/5$ and the lowest conformal weight is $-1/20$, whereas
$c_K=48/5$. The leading exponent on both sides is $-2/5$.

Corollary~\ref{cor:equivariant-rees} constructs a flat family
whose generic fiber is the charged parafermion space $\mathcal P_X$
and whose special fiber is the generalized principal subspace
$W_{B_X}$ of \cite[(1.21)]{Notes}. The involution trace on the
special fiber gives the middle series in \eqref{intro:two-traces}
after normalization. In particular, the family explains the
right-hand equality. Constructing a
deformation of the pair $(\mathcal V_X,\mathcal M_X)$ that
recovers the ordinary principal subspace is a further problem,
suggested by the type $A$ results of Stoyanovsky
\cite{Stoyanovsky} and Creutzig--Garner \cite{CG}.
We formulate it in Section~\ref{sec:conclusions}.

At higher levels in types $D,E$, our affine calculations give
explicit bosonic expressions for the proposed twining characters.
We compare them with the Nahm sums beyond the range in which
agreement follows from the generic character. Reflection of the
parafermion quasiparticle charges gives the expected quadratic
form at every level. Extending the equivariant degeneration
beyond affine level three remains open.

Sections~\ref{sec:preliminaries} and~\ref{sec:heisenberg} fix the
character conventions and prove the growth, Heisenberg reduction,
and modular comparison results. Sections~\ref{sec:A}--\ref{sec:Dhigher}
treat the classical types. Sections~\ref{sec:E6}--\ref{sec:Ehigher}
treat the exceptional types. The uniform degeneration at affine
level three is proved in Subsection~\ref{E7:parafermion-proof}.
Section~\ref{sec:fold} explains the higher-level folding, and
Section~\ref{sec:conclusions} discusses the higher-level conjecture
and the deformation problem.

{\bf Use of AI.}  The core ideas in this paper are due to the author and are strongly influenced by our previous work \cite{FM} on Rogers--Ramanujan series expressed as twining and twisted characters. In Part~I \cite{Notes}, we observed that $E_7$ also required a parafermion twining character, which led to the general conjecture. Proofs of the results were obtained through numerous prompts to ChatGPT; most are relatively straightforward and were essentially known to the author (e.g. $A$-type). However, the $E_7$ case required some new ideas (see Part 1 \cite{Notes}), which were generated through several ChatGPT prompts. All proofs were proofread and edited, and we carried out several independent numerical checks in Mathematica. The modularity results used are standard.

\section{Principal subspaces and character conventions}\label{sec:preliminaries}

Fix a simple Lie algebra $\g$ of type $X_r$, with Cartan
subalgebra $\h$, root lattice $Q$, and Coxeter number $h$.
We normalize roots to have squared length two. Thus
$h=h^\vee$ and $\dim\g=r(h+1)$. In addition to the notation
of the introduction, set
\[
 (a;q)_m=\prod_{j=0}^{m-1}(1-aq^j),\qquad
 (a;q)_\infty=\prod_{j\geq0}(1-aq^j),\qquad
 \eta(\tau)=q^{1/24}(q;q)_\infty.
\]
Multiple entries in a Pochhammer symbol denote a product.

Let $\mathfrak n_+$ be the full positive nilpotent subalgebra.
The principal subspace of the integrable affine vacuum module is
\[
 W(k\Lambda_0)=
 U(\mathfrak n_+\otimes\mathbb C[t,t^{-1}])v_{k\Lambda_0}
 \subset L_k(\g).
\]
We use its homogeneous grading, in which $x\otimes t^{-m}$ has
degree $m$. With all root variables specialized to one,
\[
 \Tr_{W(k\Lambda_0)}q^{L_0}=H_{\g,k}(q),
\]
where the right side is \eqref{eq:nahm}. In particular we use
the currents attached to positive roots.

Write $M_{\h}$ for the Cartan Heisenberg vertex algebra and set
\begin{equation}\label{eq:levels}
 \ell=2k+1,\qquad \kappa=h+2k+1,\qquad
 K(\g,\ell)=\Com(M_{\h},L_\ell(\g)).
\end{equation}
Our Chevalley convention is
$\sigma(h_i)=-h_i$, $\sigma(e_i)=-f_i$, and
$\sigma(f_i)=-e_i$. The lift fixes the affine vacuum and
restricts to the parafermion algebra. We abbreviate its
unnormalized trace by
\begin{equation}\label{eq:T}
 T_{\g,k}(q)=\Tr_{K(\g,2k+1)}\sigma q^{L_0}.
\end{equation}
Whenever the affine level $\ell$ is arbitrary we write
$c_{\rm aff}=\ell\dim\g/(\ell+h)$ and $c_K=c_{\rm aff}-r$.
For $\ell=2k+1$ these specialize to
\begin{align}
 c_{\rm aff}&=\frac{(2k+1)r(h+1)}{h+2k+1},\notag\\
 c_K&=c_{\rm aff}-r=\frac{2krh}{h+2k+1}.
 \label{eq:central}
\end{align}
To normalize the principal character, we next compute its
exponential growth constant.

\subsection{The ADE growth constant}\label{subsec:ADE-growth}

Define $c_{\rm eff}$ by
\[
 c_{\rm eff}(\g,k)=\frac6{\pi^2}\lim_{\varepsilon\to0^+}
 \varepsilon\log H_{\g,k}(e^{-\varepsilon}).
\]
The matrix $A=C\otimes M_k$ is positive definite, since
$M_k=UU^{\mathsf T}$ for $U_{ab}=\mathbf1_{b\leq a}$.
Put $I=\{1,\ldots,r\}\times\{1,\ldots,k\}$. The asymptotic
formula of \cite{VZ} gives
\begin{equation}\label{eq:higher-principal-dilog}
 c_{\rm eff}(\g,k)=\frac6{\pi^2}\sum_{u\in I}L(1-x_u),
 \qquad 1-x_u=\prod_{v\in I}x_v^{A_{uv}}.
\end{equation}
Here $x$ is the unique solution in $(0,1)^I$, and
\[
 L(x)=\operatorname{Li}_2(x)+\tfrac12\log x\log(1-x)
\]
is the Rogers dilogarithm.

\begin{theorem}\label{thm:higher-ADE-effective}
For $\g$ of type $A$, $D$ or $E$ and every $k\geq1$,
\begin{equation}\label{eq:higher-ADE-effective}
 c_{\mathrm{eff}}(\g,k)
 =\frac{rkh}{h+2k+1}
 =\frac{k(\dim\g-r)}{h+2k+1}.
\end{equation}
\end{theorem}
\begin{proof}
Put $\ell=2k+1$. Consider the positive definite parafermionic
matrix
\[
 K_{(i,a),(j,b)}=(C_{\g})_{ij}
       \left(\min(a,b)-\frac{ab}{\ell}\right),
 \qquad 1\leq a,b\leq\ell-1.
\]
The factor in parentheses is the inverse Cartan matrix of
$A_{\ell-1}$. The unique solution in $(0,1)^{r(\ell-1)}$ of
the corresponding Nahm equations is invariant under the
simultaneous reflection $a\mapsto\ell-a$. For $1\leq a,b\leq k$,
\[
 K_{(i,a),(j,b)}+K_{(i,a),(j,\ell-b)}
 =(C_{\g})_{ij}\min(a,b).
\]
Thus folding by this reflection gives exactly the equations for
$A=C_{\g}\otimes M_k$.
Every orbit has two elements, so the principal subspace
dilogarithm sum is half the parafermionic sum. To match the
usual constant $Y$-system, denote the solution for $K$ by $z$.
Put $Y_{i,a}=(1-z_{i,a})/z_{i,a}$ and apply the $A_{\ell-1}$
Cartan matrix to the logarithmic equations in the charge index.
Exponentiating gives
\[
 Y_{i,a}^2=
 \frac{\prod_{j\sim i}(1+Y_{j,a})}
 {(1+Y_{i,a-1}^{-1})(1+Y_{i,a+1}^{-1})},
 \qquad Y_{i,0}^{-1}=Y_{i,\ell}^{-1}=0.
\]
Since $1-z_{i,a}=Y_{i,a}/(1+Y_{i,a})$, the simply laced
dilogarithm identity \cite[Corollary 1.9]{Nakanishi} then gives
\[
 c_{\mathrm{eff}}(\g,k)
 =\frac12\left(\frac{\ell\dim\g}{h+\ell}-r\right)
 =\frac{rkh}{h+2k+1},
\]
using $h^\vee=h$ and $\dim\g=r(h+1)$.
\end{proof}

Combining Theorem~\ref{thm:higher-ADE-effective} with
\eqref{eq:central} gives $c_K=2c_{\rm eff}$. Hence, for
$f_{\g,k}(\tau)=q^{-c_{\rm eff}/24}H_{\g,k}(q)$, the normalized
form of Conjecture~\ref{conj:ADE-all-levels} is
\begin{equation}\label{eq:normalized-target}
 \Tr_{K(\g,2k+1)}\sigma q^{L_0-c_K/24}
 =f_{\g,k}(2\tau).
\end{equation}
Here $c_{\rm eff}$ measures the growth of the series. The calculation
requires no conformal vector on the principal subspace and leaves
the modularity question open.

\section{Heisenberg reduction and modular comparison}\label{sec:heisenberg}

We first reduce the parafermion trace to an affine trace by
removing the Cartan oscillators. This uses the same charge zero
argument as the generic calculation in \cite[Section 4.2]{AMsp4},
now applied to simple integrable quotients.

\begin{proposition}\label{prop:heis}
For every positive integral $\ell$, one has
\begin{equation}\label{eq:heis-quotient}
 \Tr_{K(\g,\ell)}\sigma q^{L_0-c_K/24}
 =\frac{\Tr_{L_\ell(\g)}\sigma q^{L_0-c_{\rm aff}/24}}
 {(\eta(\tau)/\eta(2\tau))^r}.
\end{equation}
\end{proposition}
\begin{proof}
The Cartan zero modes give the decomposition
\[
 L_\ell(\g)=\bigoplus_{\lambda\in Q}L_\ell(\g)[\lambda].
\]
The relation $\sigma h(0)\sigma^{-1}=-h(0)$ shows that $\sigma$
interchanges the spaces of charges $\lambda$ and $-\lambda$.
For $\lambda\ne0$, its matrix on their direct sum is off diagonal,
and its trace on every homogeneous piece is zero. Consequently only charge zero contributes, since the lattice $Q$
is torsion-free.

The charge-zero space has the Heisenberg decomposition
\[
 L_\ell(\g)[0]=M_{\h}\otimes K(\g,\ell),
 \qquad L_0=L_0^{\h}+L_0^K.
\]
The vacuum is fixed, and every Heisenberg creation operator
$h(-m)$ is negated. An oscillator of degree $m$ therefore contributes
$\sum_{a\geq0}(-1)^a q^{ma}=(1+q^m)^{-1}$. It follows that
\begin{equation}\label{eq:heis-un}
 h_r(q):=\Tr_{M_{\h}}\sigma q^{L_0^{\h}}
 =\prod_{m\geq1}(1+q^m)^{-r}
 =\left(\frac{(q;q)_\infty}{(q^2;q^2)_\infty}\right)^r.
\end{equation}
Multiplying by $q^{-r/24}$ gives
$q^{-r/24}h_r(q)=(\eta(\tau)/\eta(2\tau))^r$.
Taking the trace on the tensor product proves the proposition.
\end{proof}

\subsection{A common denominator}

Put $N=|\Delta_+|=rh/2$. On each pair of opposite root spaces the
Chevalley involution has one eigenvalue $+1$ and one eigenvalue $-1$.
On the Cartan it acts by $-1$. Its eigenspace dimensions on $\g$ are
therefore $N$ and $N+r$. The PBW oscillator denominator of the
universal affine vacuum module is consequently
\[
 \prod_{m\geq1}(1-q^m)^N(1+q^m)^{N+r}.
\]
For a generic noncritical level $\ell$, set
$N^\ell(\g)=\Com(M_{\h},V^\ell(\g))$, where
$V^\ell(\g)$ is the universal affine vacuum algebra.
Removing the Heisenberg factor gives
\begin{equation}\label{eq:AM-generic}
 \Tr_{N^\ell(\g)}\sigma q^{L_0}
 =\frac{1}{(q^2;q^2)_\infty^N}.
\end{equation}
To recover the orbifold formula of
\cite[Theorem~4.3 and the paragraph following its proof]{AMsp4},
use the Jacobi identity
$\sum_{m\in\Z}(-1)^m q^{m^2}=(q;q)_\infty^2/(q^2;q^2)_\infty$
and
$\Tr_{N^\ell(\g)}\sigma q^{L_0}=
2\Tr_{N^\ell(\g)^+}q^{L_0}-\Tr_{N^\ell(\g)}q^{L_0}$.

Define the affine numerator $\mathcal N^\sigma_{\g,k}(q)$ by
multiplying $\Tr_{L_{2k+1}(\g)}\sigma q^{L_0}$ by the universal
oscillator denominator above. Proposition~\ref{prop:heis} gives
\begin{equation}\label{eq:numerator}
 T_{\g,k}(q)=\frac{\mathcal N^\sigma_{\g,k}(q)}{(q^2;q^2)_\infty^N}.
\end{equation}
Conjecture~\ref{conj:ADE-all-levels} is therefore equivalent to
\begin{equation}\label{eq:numerator-target}
 \mathcal N^\sigma_{\g,k}(q)=(q^2;q^2)_\infty^N H_{\g,k}(q^2).
\end{equation}
The integrability relations are therefore contained in
$\mathcal N^\sigma_{\g,k}$, whose generic counterpart is $1$.

\subsection{Stabilization at increasing level}
\label{subsec:generic-limit}

The first integrability relation determines how many coefficients
of the generic product survive at finite level.

\begin{proposition}\label{prop:generic-limit}
For every positive integer $k$,
\begin{align}
 H_{\g,k}(q)&=\frac1{(q;q)_\infty^N}+O(q^{k+1}),
 \label{eq:principal-stability}\\
 T_{\g,k}(q)&=\frac1{(q^2;q^2)_\infty^N}+O(q^{2k+2}).
 \label{eq:twining-stability}
\end{align}
In particular, coefficientwise in $\mathbb Z[[q]]$,
\begin{equation}\label{eq:generic-limit}
 \lim_{k\to\infty}H_{\g,k}(q^2)
 =\lim_{k\to\infty}T_{\g,k}(q)
 =\frac1{(q^2;q^2)_\infty^N},
 \qquad
 \lim_{k\to\infty}\mathcal N^\sigma_{\g,k}(q)=1.
\end{equation}
\end{proposition}
\begin{proof}
PBW identifies the principal subspace of the universal affine
vacuum module with
$U(\mathfrak n_+\otimes t^{-1}\mathbb C[t^{-1}])$ as a graded
vector space. Its character is $(q;q)_\infty^{-N}$.
At a positive integral level $m$, the maximal proper affine
submodule is generated by $e_\theta(-1)^{m+1}\mathbf1$, of
degree $m+1$, where $\theta$ is the highest root
\cite{Kac}. Its affine highest weight structure
implies that it has no vectors of smaller degree. Hence
$V^m(\g)\to L_m(\g)$ is an isomorphism in degrees $0,\ldots,m$.
Restricting this map to the principal subspace at $m=k$ proves
\eqref{eq:principal-stability}.

At $m=2k+1$ the same map is equivariant for $\sigma$, so the
universal and simple affine twining traces agree through degree
$2k+1$. Dividing by the common Heisenberg trace
\eqref{eq:heis-un}, whose constant term is $1$, preserves this
agreement. The universal PBW calculation gives
\eqref{eq:twining-stability}. Taking the two coefficientwise
limits and using \eqref{eq:numerator} proves the remaining claims.
\end{proof}

Thus the generic formula describes the stable coefficients of
the positive-level characters. Both sides of the proposed
identity agree automatically through degree $2k+1$ after the
substitution $q\mapsto q^2$ on the principal side. The comparison
of integrability corrections starts in degree $2k+2$.
For the normalization, $c_K\to\dim\g-r=2N$, and the limiting
product becomes
\[
 q^{-2N/24}(q^2;q^2)_\infty^{-N}=\eta(2\tau)^{-N}.
\]
The generic trace at a fixed level $\ell$ has its own central
charge $\ell\dim\g/(\ell+h^\vee)-r$. The unnormalized
trace is independent of $\ell$.

\subsection{Specializing the twining Weyl formula}

Let $w_0$ be the longest finite Weyl element, $\rho$ the Weyl
vector and $\delta$ the pinned automorphism with diagram action
$-w_0$. We use the same letter for its action on all loop modes.
In the simply laced normalization we identify $\rho^\vee$ with
$\rho$.

\begin{lemma}\label{lem:principal-involution}
The Chevalley involution is conjugate by an inner automorphism to
$\delta\exp(\pi i\rho^\vee(0))$. In particular, when $w_0=-1$,
the torus element acting on a root of height $j$ by $(-1)^j$
gives the affine Chevalley trace.
\end{lemma}
\begin{proof}
Choose the principal $\slg_2$-triple with raising element
$\sum_i e_i$ and Cartan element $2\rho^\vee$. The triple is fixed
by $\delta$. A Weyl representative in this principal group sends
$2\rho^\vee$ to its negative. By regularity it normalizes the
Cartan and represents $w_0$. Its product with $\delta$ acts by
$-1$ on the Cartan, so it differs from the Chevalley involution
by a torus element. Conjugating by a square root in the torus
removes this element. Within the principal group the Weyl
representative is conjugate to the image of
$\operatorname{diag}(i,-i)$, namely $\exp(\pi i\rho^\vee)$.
The conjugation commutes with $\delta$. All these automorphisms
act on the affine vacuum module by their vacuum-preserving lifts.
\end{proof}

We recall how to group the terms of the Weyl formula. For a finite
root system $R$ let $\chi_\lambda^R$ denote the Weyl quotient
with shifted weight $\lambda+\rho_R$, allowing nondominant
$\lambda$. It vanishes for singular shifted weights. We omit $R$
when it is clear from the context.

\begin{lemma}\label{lem:translated-weyl}
For $A_{2s},A_{2s-1},E_6,E_7,E_8$ let $R$ be the finite orbit
root system, respectively $C_s,B_s,F_4,E_7,E_8$. Write $\Phi$ for
the identification of invariant weights with orbit weights,
specified in the corresponding sections. For $E_7,E_8$ it is
the identity. Define $t$ on the orbit torus by
$e^{\Phi\lambda}(t)=\exp(\pi i(\rho,\lambda))$ on invariant weights.
Then
\begin{equation}\label{eq:translated-weyl}
 \mathcal N^\sigma_{\g,k}(q)
 =\sum_{\gamma\in Q^\delta}
 q^{\kappa(\gamma,\gamma)/2+(\rho,\gamma)}
 \chi^R_{\kappa\Phi\gamma}(t).
\end{equation}
\end{lemma}
\begin{proof}
For $\delta=1$ group the Weyl--Kac sum by writing its elements
as $w t_\gamma$, with $w$ finite and $t_\gamma$ a translation.
For the pinned affine diagram automorphism the twining character
formula \cite{FSS} gives the same alternant on the fixed Weyl
group $W^\delta\ltimes Q^\delta$. The sign is the determinant on
the invariant finite space, so translations have positive sign.
The translation takes the finite part $\rho$ of the shifted
vacuum weight to $\rho+\kappa\gamma$ and adds the degree in
\eqref{eq:translated-weyl}. Under $\Phi$ the finite Weyl group
is $W(R)$ and $\Phi\rho=\rho_R$. Dividing the finite alternant by
the finite denominator gives the indicated virtual character.
The remaining denominator is the trace denominator on the
negative loop modes, already removed in \eqref{eq:numerator}.
Lemma~\ref{lem:principal-involution} gives the specialization $t$.
One can first take the quotient at a regular torus point and
then specialize.

For clarity, the pinned finite automorphism on the loop algebra
fixes the affine simple generator except in type $A_{2s}$.
Indeed in $\slg_M$ reversal of the simple generators acts on
the highest root vector by $(-1)^{M-2}$, by reversing its iterated
bracket. In $E_6$ pinning fixes the simple root vectors at the two
invariant vertices, and the highest root is in their $W^\delta$-orbit
(the short roots of $F_4$). The orbit reflections have
$\delta$-invariant representatives, obtained by multiplying the
representatives for the mutually orthogonal roots in each orbit.
In type $A_{2s}$ the two lifts differ by the loop rotation
$(-1)^{L_0}$. It replaces $q$ by $-q$ in the numerator and the
oscillator denominator. Every translation degree in the numerator
is even by \eqref{eq:Aenergy}, so \eqref{eq:translated-weyl}
holds in this case as well.
\end{proof}

\subsection{A finite criterion for the exceptional identities}\label{subsec:modular-facts}

We collect the common modularity input for the exceptional
comparisons. For the Wronskian argument see
\cite[Sections 1--2]{MilasWronskian} for modular invariant spaces,
their ordered Fourier exponents, and the associated Wronskians.

\begin{lemma}\label{lem:modular-bound}
Let $\mathcal V$ be a $d$-dimensional space of functions holomorphic
on the upper half-plane, stable under the weight-zero action of
$\mathrm{SL}_2(\Z)$. Suppose each function has a Laurent expansion
in a fractional power of $q$ with lowest exponent at least $-p$,
where $p\geq0$. Every nonzero $f\in\mathcal V$ satisfies
\[
 \operatorname{ord}_\infty f\leq p(d-1)+\frac{d(d-1)}{12}.
\]
\end{lemma}
\begin{proof}
Take a basis containing $f$ and form its Wronskian using
$(q\,d/dq)^j$ for $0\le j<d$. It is nonzero by linear
independence of the holomorphic functions. The chain rule gives
a triangular change of rows of total weight $d(d-1)$. The
determinant character has finite order since the abelianization
of $\mathrm{SL}_2(\Z)$ is finite. Applying the valence formula
to a power with trivial character bounds the order by $d(d-1)/12$.
Differentiation by $q\,d/dq$ cannot lower the order, which is
therefore at least $\operatorname{ord}_\infty f-p(d-1)$.
\end{proof}

We apply this criterion to the difference of two normalized
functions. The first is the affine trace divided by its Heisenberg
factor, and the second is the proposed character at $2\tau$.

\begin{proposition}\label{prop:exceptional-bounds}
For each $X=E_6,E_7,E_8$, let $F_X,G_X$ be the two sides of
\eqref{e6:eq:main}, \eqref{eq:E7affine}, or \eqref{e8:eq:main},
respectively. The difference $F_X-G_X$ belongs to a modular
invariant space with the bounds in the following table.
\[
\begin{array}{c|rr|rr|c}
 X&\dim\langle F_X\rangle&\dim\langle G_X\rangle&d&p&
 p(d-1)+d(d-1)/12\\\hline
 E_6&12&48&60&1&354\\
 E_7&36&18&54&1&583/2\\
 E_8&15&60&75&2&1221/2
\end{array}
\]
Here $\langle F\rangle$ denotes the span of the modular translates
of $F$, and the displayed dimensions are upper bounds.
\end{proposition}
\begin{proof}
Let $m$ be the number of $\sigma$-stable integrable affine
modules. The modular transforms of their $(1,\sigma)$ traces
lie in the three sectors $(1,\sigma),(\sigma,1),(\sigma,\sigma)$
by orbifold modularity \cite{DLM}. Each sector contributes at most
$m$ dimensions. Indeed, the stabilizer of $(1,\sigma)$ acts on
the span of the $m$ initial traces, and its index is three.
The corresponding Heisenberg factors are
\[
 h_{01}=\left(\frac{\eta(\tau)}{\eta(2\tau)}\right)^r,
 \qquad h_{10}=\left(\frac{\eta(\tau)}{\eta(\tau/2)}\right)^r,
 \qquad h_{11}=h_{10}(\tau+1)
\]
up to nonzero constants. They have no zeros on the upper half-plane
and transform by permutation up to scalars. Division sector by
sector preserves the bound $3m$. The twisted and untwisted
integrable modules have nonnegative Sugawara energy, so the pole
order of a quotient is at most $c_{\rm aff}/24+r/48$.

At affine level three the numbers of invariant modules are
$4,12,5$, respectively. For $E_6$, the diagram invariant labels
satisfy $a_1=a_5=a$, $a_2=a_4=b$, and
$2a+4b+3a_3+2a_6\leq3$, giving four possibilities.
The $E_7,E_8$ involutions are inner, so all integrable labels
are invariant. The preceding observations give affine dimensions
$12,36,15$ and pole bounds $31/40,15/16,73/66$.

If $f$ lies in a modular invariant space of dimension $b$ with
pole bound $a$, the translates of $f(2\tau)$ lie in a space of
dimension at most $3b$ with pole bound $2a$. Indeed, reduction
of the determinant-two matrices gives the three arguments
$2\tau$, $\tau/2$, and $(\tau+1)/2$.
For $E_6$, the four $L_1(\spg_6)$ and four $(3,5)$ Virasoro
characters give $16$ products, with smallest normalized exponent
$-1/5$. Their doubled arguments give dimension at most $48$
and pole order at most $2/5$. For $E_7$, the distinct $E_6$
and $A_6$ lattice characters span spaces of dimensions at most
$2$ and $4$. Doubling gives dimension at most $18$ and pole
order at most $1/2$.

For $E_8$ we use the ordinary and parity-twisted modules of
$\mathcal A=L_1(\ospg_{1|8})$. Up to parity they have the five
ordinary labels $(1^j,0^{4-j})$ and five Ramond labels
$((3/2)^j,(1/2)^{4-j})$, $0\le j\le4$
\cite[Theorem~4.2 and Corollary~4.4]{CGL}. The algebra is
$C_2$-cofinite \cite[Theorem~7.1]{CL} and is a finite conformal
extension of $L_1(\spg_8)\otimes\mathcal W_{-49/11}(\spg_8)$
\cite{CGL}. Restriction to this rational subalgebra makes
a grading-restricted module in either sector ordinary, since the
conformal vectors coincide. Semisimplicity in both sectors follows
from the cited results.
The modular trace theorem \cite[Theorem~1.3]{vE} with the parity
group applies. At the vacuum insertion the two traces on each
module are its character and supercharacter. Odd traces vanish
there. Since each parity component has character half the sum
or difference of these traces, the dimension is at most $20$
before doubling and $60$ afterwards. The affine and principal
$\mathcal W$ factors have exponents bounded below by $-6/24$ and
$-4/24$, respectively, by their Weyl formulas \cite[Appendix~D]{CGL}.
Thus the doubled products have pole order at most $5/6$.
Combining the two bounds in each type proves the proposition.
\end{proof}

In each comparison we clear the common Euler denominator, which
has constant term one. If the resulting numerators agree through
degree $M$ and their common prefactor is $q^{-\alpha}$, the
difference of the normalized functions has order at least
$M+1-\alpha$. We give the finite ranges for the three calculations
in Sections~\ref{sec:E6}, \ref{sec:E7} and~\ref{sec:E8}.

\section{Type \texorpdfstring{$A$}{A} at every positive integral level}\label{sec:A}

For a vector $v=(v_1,\ldots,v_s)$ put
\[
 \Delta(v^2)=\prod_{i<j}(v_j^2-v_i^2),\qquad
 \Xi(v)=\left(\prod_i v_i\right)\Delta(v^2).
\]

\subsection{The principal subspace formulas}

\begin{theorem}\label{thm:A-bosonic}
For $s,k\geq1$, put $a=(1,2,\ldots,s)$ and
$b=(\frac12,\frac32,\ldots,s-\frac12)$. Then
\begin{align}
 H_{A_{2s},k}(t)
 &=\frac{1}{(t;t)_\infty^{s(2s+1)}}
 \sum_{u\in\Z^s}\frac{\Xi(\kappa u+a)}{\Xi(a)}
 t^{\kappa\norm{u}^2/2+(a,u)},
 &\kappa&=2(s+k+1),\label{eq:Aeven}\\
 H_{A_{2s-1},k}(t)
 &=\frac{1}{(t;t)_\infty^{s(2s-1)}}
 \sum_{u\in\Z^s}(-1)^{\sum_i u_i}
 \frac{\Delta((\kappa u+b)^2)}{\Delta(b^2)}
 t^{\kappa\norm{u}^2/2+(b,u)},
 &\kappa&=2s+2k+1.\label{eq:Aodd}
\end{align}
\end{theorem}

The even-rank formula is due to Feigin--Stoyanovsky in rank two
and Stoyanovsky in general \cite{FS,Stoyanovsky}. It is recorded
in \cite[Theorem 2.1]{WZ}, whose parameter $k$ is $k+1$ in our
notation. The odd-rank formula is \cite[Theorem 1.1]{CG}.
These formulas identify
the left sides with the homogeneous vacuum character of
$L_k(\spg_{2s})$ and the homogeneous vacuum supercharacter of
$L_k(\ospg_{1|2s})$, respectively. In particular they supply the
required bosonic numerators independently of any parafermion trace.

\subsection{The affine twining numerator}

For $A_{M-1}$ the map $\Phi$ of Lemma~\ref{lem:translated-weyl}
reads the positive half of the coordinates of the Weyl vector
in increasing order, and uses these same positions for every
invariant weight. Thus $\Phi\rho=a$ for $M=2s+1$ and $\Phi\rho=b$
for $M=2s$.

\begin{lemma}\label{lem:A-numerator}
With the notation of Theorem~\ref{thm:A-bosonic}, one has
\begin{align}
 \mathcal N^\sigma_{A_{2s},k}(q)
 &=\sum_{u\in\Z^s}\frac{\Xi(\kappa u+a)}{\Xi(a)}
 q^{\kappa\norm{u}^2+2(a,u)},\label{eq:AevenN}\\
 \mathcal N^\sigma_{A_{2s-1},k}(q)
 &=\sum_{u\in\Z^s}(-1)^{\sum_i u_i}
 \frac{\Delta((\kappa u+b)^2)}{\Delta(b^2)}
 q^{\kappa\norm{u}^2+2(b,u)}.\label{eq:AoddN}
\end{align}
\end{lemma}
\begin{proof}
In the standard realization of $A_{M-1}$ in
$\{(x_1,\ldots,x_M):\sum x_i=0\}$, the fixed translation vectors are
\begin{align*}
 &(u_s,\ldots,u_1,0,-u_1,\ldots,-u_s),&& M=2s+1,\\
 &(u_s,\ldots,u_1,-u_1,\ldots,-u_s),&& M=2s.
\end{align*}
Their squared norm is $2\norm{u}^2$. The pairing with the $A$ Weyl
vector is $2(a,u)$ in the first case and $2(b,u)$ in the second.
Thus the translated affine conformal degree
$\kappa(\gamma,\gamma)/2+(\rho,\gamma)$ becomes
\begin{equation}\label{eq:Aenergy}
 \kappa\norm{u}^2+2(a,u)\quad\hbox{or}\quad
 \kappa\norm{u}^2+2(b,u).
\end{equation}
These are exactly the exponents in \eqref{eq:Aeven} and
\eqref{eq:Aodd} after $t=q^2$.

On a fixed weight with coordinates $v$, the inner factor of
Lemma~\ref{lem:principal-involution} has phase
$\exp(2\pi i(a,v))$ or $\exp(2\pi i(b,v))$, respectively.
In even rank $v\in\Z^s$ and the phase is one. The $C_s$ alternant
quotient at the identity is
\begin{equation}\label{eq:Cconfluence}
 \lim_{z\to0}
 \frac{\det(\sinh(v_jz_i))_{i,j=1}^s}
 {\det(\sinh(a_jz_i))_{i,j=1}^s}
 =\frac{\Xi(v)}{\Xi(a)}.
\end{equation}
Indeed the first nonzero term of each determinant uses the powers
$z_i,z_i^3,\ldots,z_i^{2s-1}$. Its coefficient is the determinant
of $v_j^{2i-1}/(2i-1)!$. The factorials and the alternant in the
$z_i$ cancel in the ratio, leaving exactly \eqref{eq:Cconfluence}.
Substitution of $v=\kappa u+a$ gives its summand.

In odd rank the orbit root system is $B_s$. The inner factor in the
Chevalley involution specializes its torus coordinates at $-1$, so
write $z_i=\pi i+w_i$. For every half-integer $v_j$,
\[
 \sinh(v_j(\pi i+w_i))
 =i(-1)^{v_j-1/2}\cosh(v_jw_i).
\]
Here $v_j=\kappa u_j+b_j$ and $\kappa$ is odd. Relative to the
denominator with $v=b$, the product of column phases is
\[
 (-1)^{\sum_j(v_j-b_j)}=(-1)^{\sum_j u_j}.
\]
The first nonzero term of the hyperbolic cosine determinant uses
the powers $1,w_i^2,\ldots,w_i^{2s-2}$. Thus
\begin{equation}\label{eq:Bconfluence}
 \lim_{w\to0}\frac{\det(\cosh(v_jw_i))}
 {\det(\cosh(b_jw_i))}
 =\frac{\Delta(v^2)}{\Delta(b^2)}.
\end{equation}
Substituting these two ratios and the column phases into
\eqref{eq:translated-weyl} proves both formulas.
\end{proof}

\begin{theorem}\label{thm:Atrace}
For $n,k\geq1$,
\[
 \Tr_{K(\slg_{n+1},2k+1)}\sigma q^{L_0}
 =H_{A_n,k}(q^2).
\]
\end{theorem}
\begin{proof}
By Lemma~\ref{lem:A-numerator}, for $n=2s$ we divide \eqref{eq:AevenN} by $(q^2;q^2)_\infty^{s(2s+1)}$
and use \eqref{eq:Aeven} at $t=q^2$. For $n=2s-1$, do the same
with \eqref{eq:AoddN} and \eqref{eq:Aodd}. In both cases
the denominator is the one in \eqref{eq:numerator}.
\end{proof}

\subsection{Rank one and the Lepowsky--Wilson construction}\label{subsec:LW}

For $s=1$, the Vandermonde quotient in \eqref{eq:Aodd} is one,
so the type $A$ formula reduces to
\begin{equation}\label{eq:A1all}
 H_{A_1,k}(q)=\frac1{(q;q)_\infty}
 \sum_{u\in\Z}(-1)^u q^{((2k+3)u^2+u)/2}.
\end{equation}
For $k=1$ this is the bosonic first Rogers--Ramanujan formula.
Theorem~\ref{thm:Atrace} at $n=k=1$ recovers the twining identity
\eqref{intro:eq:FM}. Lepowsky and Wilson's construction
uses principal Heisenberg vacuum spaces at level three, whose
Heisenberg factor is $(q;q^2)_\infty^{-1}$
\cite{LW82,LW84,LW85}. In the inner-twisted realization the change of grading
replaces $q$ by $q^{1/2}$. The vacuum spaces are the twisted Potts
modules of lowest weights $1/8$ and $1/40$ \cite{FM,JW}.

If $\mathbf f$ is the normalized $(2,5)$ character vector,
the twining and twisted Potts vectors are
$\mathbf f(2\tau)$ and $\mathbf f(\tau/2)$. Modular inversion
exchanges their spans via the $(2,5)$ $S$-matrix
\cite[Section~5]{FM}. Thus the classical
construction uses twisted modules and principal grading,
whereas the present identity uses a trace on an untwisted
parafermion module with homogeneous grading. In higher rank
the principal twist generally differs from the Chevalley involution.

\section{Type \texorpdfstring{$D$}{D} at level one}\label{sec:Dlevelone}

For $n\geq4$, put $H_{D_n}=H_{D_n,1}$ and $S(m)=\sum_i m_i$.
The finite reduction of Part~I \cite[Theorem~4.1]{Notes} treats
both parities of $n$ by the same recurrence. The subsequent
evaluation of the seeds and branching functions
\cite[Subsection~6.8, (6.39) and (6.45)]{Notes}
gives the equivalent expressions
\begin{align}
 H_{D_n}(q)&=\frac1{(q;q)_\infty^n}
 \sum_{m\in\Z^n}(-1)^{S(m)}
 q^{\norm m^2/2+S(m)^2+S(m)/2},\label{eq:Dtheta}\\
 H_{D_n}(q)&=\CT_x(q^2;q^2)_\infty(x,q^2/x;q^2)_\infty
 (-x,-q/x;q)_\infty^n.\label{eq:Dct}
\end{align}
We recover the theta series in \eqref{eq:Dtheta} from a different
constant term. The following projection will also be used in
Section~\ref{sec:Dhigher}.

\subsection{The orthogonal pair and the vacuum projection}

Let $U=\mathbb C^{2n}$ and $V=\mathbb C^{2k+1}$ be orthogonal
spaces. Write $\mathcal F(U\otimes V)$ for the free fermion
vertex superalgebra in the Neveu--Schwarz sector. For $k\ge2$
put $\mathfrak b_k=\sog_{2k+1}$ and $l_k=2n$. For $k=1$ use the
normalization $\mathfrak b_1=\slg_2$, $l_1=4n$. In both cases
choose torus coordinates so that the eigenvalues on $V$ are
$1,x_1,x_1^{-1},\ldots,x_k,x_k^{-1}$. Denote by $\mathcal D_k$
the corresponding affine Weyl denominator with the Weyl monomial
removed. In rank one we have
\[
 \mathcal D_1(x;q)=(1-x^{-1})(q;q)_\infty(qx,q/x;q)_\infty.
\]

\begin{lemma}\label{lem:D-projection}
For $k\ge1$ there is a conformal embedding
\begin{equation}\label{eq:Dembed}
 L_{2k+1}(\sog_{2n})\otimes L_{l_k}(\mathfrak b_k)
 \subset\mathcal F(U\otimes V)^{\rm even}.
\end{equation}
The parafermion trace is
\begin{equation}\label{dh:eq:ct}
 T_{D_n,k}(q)=\CT_{x_1,\ldots,x_k}
 \mathcal D_k(x;q)\prod_{a=1}^k(qx_a^2,q/x_a^2;q^2)_\infty^n .
\end{equation}
\end{lemma}
\begin{proof}
By orthogonal affine duality \cite{Hasegawa,JL}, the multiplicity
space of the $\mathfrak b_k$ vacuum in \eqref{eq:Dembed} is precisely
$L_{2k+1}(\sog_{2n})$. Here we take the commutant of the factor on
the odd-dimensional space $V$ \cite[Subsection~4.2.2]{JL}.
For $\dim V=3$ the vector representation is the adjoint
representation of $\slg_2$, which accounts for the factor two
in $l_1$.

Choose $s$ on $U$ interchanging the isotropic basis vectors in
each hyperbolic plane. It negates the diagonal Cartan by conjugation
and hence represents the Chevalley involution up to torus conjugacy.
The eigenvalues of $s$ are $n$ copies each of $1$ and $-1$.
For each eigenvalue $z$ on $V$ the pair $z,-z$ contributes
$1-z^2q^{2j+1}$ at fermion degree $j+\tfrac12$. Thus the trace,
with the torus variables retained, is
\begin{equation}\label{dh:eq:fermi}
 (q;q^2)_\infty^n\prod_{a=1}^k(qx_a^2,q/x_a^2;q^2)_\infty^n.
\end{equation}
Inserting fermion parity replaces $s$ by $-s$, with the same
spectrum. Averaging therefore gives \eqref{dh:eq:fermi} on the
even part as well.

Multiplication by $\mathcal D_k$ followed by the constant term
selects the $\mathfrak b_k$ vacuum. Indeed, for a module of
highest weight $\lambda$ the possible finite exponents in its
Weyl--Kac numerator are
\[
 w(\lambda+\rho)+(l_k+h^\vee_{\mathfrak b_k})\gamma-\rho ,
 \qquad w\in W(\mathfrak b_k),\quad\gamma\in Q^\vee(\mathfrak b_k).
\]
Here $\rho$ is the Weyl vector of $\mathfrak b_k$. Both
$\lambda+\rho$ and $\rho$ lie in the interior of the shifted
fundamental affine alcove. Consequently the exponent vanishes
only for $\lambda=0$, $w=1$, $\gamma=0$, with coefficient one.
In rank one this amounts to testing the powers $x^{j+(4n+2)v}$
and $x^{-j-1+(4n+2)v}$ for $0\le j\le2n$, $v\in\Z$.
Only even finite highest weights $2j\omega_1$ occur, since $V$
is the adjoint representation. The vacuum projection thus gives
the affine trace with its homogeneous grading. Finally
$h_n(q)=(q;q^2)_\infty^n$ by \eqref{eq:heis-un}. Dividing by this
factor gives \eqref{dh:eq:ct}.
\end{proof}

\subsection{The level-one trace}

\begin{theorem}\label{thm:Dtrace}
For $n\geq4$,
\[
 \Tr_{K(\sog_{2n},3)}\sigma q^{L_0}=H_{D_n}(q^2).
\]
More precisely,
\begin{equation}\label{eq:Dnumerator}
 \mathcal N^\sigma_{D_n,1}(q)
 =(q^2;q^2)_\infty^{n(n-2)}\sum_{m\in\Z^n}(-1)^{S(m)}
 q^{\norm m^2+2S(m)^2+S(m)}.
\end{equation}
\end{theorem}
\begin{proof}
At $k=1$ Lemma~\ref{lem:D-projection} gives
\begin{equation}\label{eq:Dtct}
 T_{D_n,1}(q)=\CT_x\mathcal D_1(x;q)(qx^2,q/x^2;q^2)_\infty^n.
\end{equation}
The Jacobi triple product gives
\begin{align*}
 \mathcal D_1(x;q)&=\sum_{l\in\Z}(-1)^l q^{l(l-1)/2}x^{-l},\\
 (q^2;q^2)_\infty(qx^2,q/x^2;q^2)_\infty
 &=\sum_{m\in\Z}(-1)^m q^{m^2}x^{2m}.
\end{align*}
Taking the constant term forces $l=2S(m)$. Replacing $m$ by
$-m$ gives
\begin{equation}\label{eq:Dtrace-theta}
 T_{D_n,1}(q)=\frac{\sum_{m\in\Z^n}(-1)^{S(m)}
 q^{\norm m^2+2S(m)^2+S(m)}}{(q^2;q^2)_\infty^n}.
\end{equation}
This is \eqref{eq:Dtheta} at $q^2$. Multiplication by
$(q^2;q^2)_\infty^{n(n-1)}$ gives \eqref{eq:Dnumerator}.
\end{proof}

The two supercharacter realizations of Part~I
\cite[Theorems~1.3 and~1.4]{Notes} now give, for either parity,
\[
 (\sch\mathcal M_{D_n})(2\tau)
 =\Tr_{K(\sog_{2n},3)}\sigma q^{L_0-n(n-1)/(6(2n+1))}.
\]
For odd $n$ the grading on the left is the auxiliary parity
on the multiplicity modules of \cite[(1.15)--(1.16)]{Notes}.

\subsection{Modular normalization}

Completing the square in \eqref{eq:Dtheta}, with
$A=I+2\mathbf1\mathbf1^{\mathsf T}$, gives
\[
 \frac12m^{\mathsf T}Am+\frac12\mathbf1^{\mathsf T}m
 =\frac12(m+\delta)^{\mathsf T}A(m+\delta)
   -\frac{n}{8(2n+1)},\qquad
 \delta=\frac{\mathbf1}{2(2n+1)}.
\]
Since $(q;q)_\infty^{-n}=q^{n/24}\eta(\tau)^{-n}$, the resulting
normalization exponent is
\[
 \frac n{24}-\frac{n}{8(2n+1)}
 =\frac{n(n-1)}{12(2n+1)}=\frac{c_{\rm eff}(D_n,1)}{24}.
\]
Thus $q^{-c_{\rm eff}/24}H_{D_n}(q)$ is a theta function with
rational characteristics divided by $\eta^n$. This also proves
its congruence modularity from the bosonic formula.

\section{Type \texorpdfstring{$D$}{D} at higher levels}\label{sec:Dhigher}

Let $n\geq4$ and $k\geq2$, and abbreviate
$T_{n,k}=T_{D_n,k}$. The principal subspace sum is
\eqref{eq:nahm} with Cartan matrix $C_{D_n}$. We number the
$D_n$ edges by
\[
 (1,2),\ldots,(n-3,n-2),\quad(n-2,n-1),\quad(n-2,n).
\]
The affine level in the twining trace is $2k+1$. Formula
\eqref{eq:central} specializes to
\[
 c_K=\frac{4kn(n-1)}{2n+2k-1},\qquad
 c_{\mathrm{eff}}=\frac{2kn(n-1)}{2n+2k-1}=\frac{c_K}{2}.
\]
We evaluate the constant term of Lemma~\ref{lem:D-projection}
and compare it with the principal subspace sum.

\subsection{The higher-rank vacuum projection}

For $k\geq2$ use the standard coordinates for $B_k$, with positive
roots $e_i$ and $e_i\pm e_j$ for $i<j$. If
$\alpha=\sum_i\alpha_i e_i$, write $x^\alpha=\prod_i x_i^{\alpha_i}$.
Define
\begin{equation}\label{dh:eq:den}
 \mathcal D_k(x;q)=(q;q)_\infty^k
 \prod_{\alpha\in B_k^+}(1-x^{-\alpha})
 \prod_{\alpha\in B_k}(qx^\alpha;q)_\infty.
\end{equation}

In \eqref{dh:eq:ct} the finite exponents of this denominator
determine a periodic sign. Put
\[
 d=2k-1,\qquad \rho=(k-\tfrac12,k-\tfrac32,\ldots,\tfrac12),\qquad
 \Gamma_k=\{\gamma\in\Z^k:\textstyle\sum_a\gamma_a\in2\Z\}.
\]
Thus $\Gamma_k=Q^\vee(B_k)$. Let $W_k$ be the signed permutation
group on $k$ coordinates. For $S\in\Z^k$ set
\begin{equation}\label{dh:eq:eps}
 \varepsilon_k(S)=
 \sum_{w\in W_k}\det(w)
 \mathbf1_{\{(\rho-w\rho-2S)/d\in\Gamma_k\}}.
\end{equation}

\begin{lemma}\label{lem:D-sign}
The function $\varepsilon_k$ is periodic modulo $d$ in each
coordinate, takes values in $\{0,1,-1\}$, and is nonzero on
$2^{k-1}k!$ residue classes.
\end{lemma}
\begin{proof}
Adding $d e_a$ to $S$ subtracts $2e_a$ from the vector in the
indicator. Modulo $d$ the signed entries of $\rho$ are distinct
except for $d/2\equiv-d/2$. A compatible signed permutation is
therefore unique up to the sign of this entry. Its two choices
change the sum of the translation coordinates by one, and exactly
one lies in $\Gamma_k$. Since $2$ is invertible modulo $d$, the
$2^k k!$ signed permutations give $2^{k-1}k!$ distinct classes.
\end{proof}

\subsection{The theta formula}

For $M=(m_{i,a})\in\Z^{n\times k}$ put
$S_a=\sum_{i=1}^n m_{i,a}$ and $|S|=\sum_aS_a$.

\begin{proposition}\label{dh:prop:theta}
For $n\geq4$ and $k\geq2$,
\begin{equation}\label{dh:eq:theta-trace}
 T_{n,k}(q)=\frac{1}{(q^2;q^2)_\infty^{nk}}
 \sum_{M\in\Z^{n\times k}}
 (-1)^{|S|}\varepsilon_k(S)
 q^{\sum_{i,a}m_{i,a}^2+\frac{2}{d}(\norm{S}^2-\rho\cdot S)}.
\end{equation}
Every nonzero summand has an even integer exponent. Hence
$T_{n,k}(q)=J_{n,k}(q^2)$, where
\begin{equation}\label{dh:eq:J}
 J_{n,k}(q)=\frac{1}{(q;q)_\infty^{nk}}
 \sum_{M\in\Z^{n\times k}}
 (-1)^{|S|}\varepsilon_k(S)
 q^{\frac12\sum_{i,a}m_{i,a}^2+\frac1d(\norm{S}^2-\rho\cdot S)}.
\end{equation}
\end{proposition}

\begin{proof}
The affine denominator identity is
\begin{equation}\label{dh:eq:aff-den}
 \mathcal D_k(x;q)=
 \sum_{\gamma\in\Gamma_k}\sum_{w\in W_k}
 \det(w)q^{\frac d2\norm{\gamma}^2+(w\rho,\gamma)}
 x^{d\gamma+w\rho-\rho}.
\end{equation}
Jacobi's triple product gives, for each of the $nk$ fermion factors,
\begin{equation}\label{dh:eq:triple}
 (qx_a^2,q/x_a^2;q^2)_\infty
 =\frac{1}{(q^2;q^2)_\infty}\sum_{m\in\Z}(-1)^m q^{m^2}x_a^{2m}.
\end{equation}
Substitute \eqref{dh:eq:aff-den} and \eqref{dh:eq:triple} into
\eqref{dh:eq:ct}. The constant term condition is the vector equation
\[
 d\gamma+w\rho-\rho+2S=0.
\]
For a fixed $S$, the sum of the admissible Weyl signs is exactly
$\varepsilon_k(S)$. Moreover,
\begin{align*}
 \frac d2\norm{\gamma}^2+(w\rho,\gamma)
 &=\frac{\norm{d\gamma+w\rho}^2-\norm{\rho}^2}{2d}\\
 &=\frac{\norm{\rho-2S}^2-\norm{\rho}^2}{2d}
 =\frac2d(\norm{S}^2-\rho\cdot S).
\end{align*}
This proves \eqref{dh:eq:theta-trace}.

For completeness, integrality and parity do not require the proposed
Nahm identity. If $\varepsilon_k(S)\ne0$, the first expression above
is integral because $\norm{\gamma}^2$ and $\sum_a\gamma_a$ are both even,
while the coordinates of $w\rho$ are half-integers. Put
$r_a=2\rho_a$, so every $r_a$ is odd. The correction to
$\sum_{i,a}m_{i,a}^2$ is the integer
\[
 \frac{2\sum_aS_a^2-\sum_ar_aS_a}{d}.
\]
As $d$ is odd, its parity is $\sum_a S_a$. The parity of
$\sum_{i,a}m_{i,a}^2$ is the same. Their sum is even.
All original terms in \eqref{dh:eq:aff-den} have nonnegative degree,
so no negative powers are introduced in the constant term calculation.
\end{proof}

One can also state the result as a bosonic numerator. The universal
affine vacuum trace, after removing its Heisenberg trace, is
$(q^2;q^2)_\infty^{-n(n-1)}$. Thus, if
$\mathcal N_{n,k}(q)=(q^2;q^2)_\infty^{n(n-1)}T_{n,k}(q)$, then
\begin{equation}\label{dh:eq:numerator}
 \mathcal N_{n,k}(q)=(q^2;q^2)_\infty^{n(n-1-k)}
 \sum_M(-1)^{|S|}\varepsilon_k(S)
 q^{\sum_{i,a}m_{i,a}^2+\frac2d(\norm S^2-\rho\cdot S)}.
\end{equation}
The remaining problem is to identify this expression with the
principal subspace numerator.

\subsection{Modular normalization}

Write $D=2n+2k-1=d+2n$ and $B=I_n+\frac2d\mathbf1\mathbf1^{\mathsf T}$.
For the $a$th column $m_a$ of $M$ put
$z_a=m_a-\frac{\rho_a}{D}\mathbf1$. Completing the square gives
\begin{equation}\label{dh:eq:square}
 \frac12\sum_{i,a}m_{i,a}^2+
 \frac1d(\norm S^2-\rho\cdot S)
 =\frac12\sum_a z_a^{\mathsf T}Bz_a-
 \frac{n\norm\rho^2}{2dD}.
\end{equation}
Since $\norm\rho^2=k(4k^2-1)/12$, define
\[
 \Theta_{n,k}(\tau)=
 \sum_M(-1)^{|S|}\varepsilon_k(S)
 q^{\frac12\sum_a z_a^{\mathsf T}Bz_a},\qquad q=e^{2\pi i\tau}.
\]
Then
\begin{equation}\label{dh:eq:modular}
 q^{-c_{\mathrm{eff}}/24}J_{n,k}(q)
 =\frac{\Theta_{n,k}(\tau)}{\eta(\tau)^{nk}}.
\end{equation}
The positive definite rational form and the signs, periodic modulo
$2d$, express $\Theta_{n,k}$ as a finite sum of lattice coset
theta functions. Indeed, all shifts are rational, so one can
choose a common even sublattice on whose cosets the signs are
constant and whose dual contains the shifted summation lattices.
The theta transformation law and the eta multiplier then give
congruence modularity of the weight-zero quotient
\eqref{dh:eq:modular}.

Formally setting $k=1$, $d=1$, $\rho=1/2$ and $\Gamma_1=2\Z$
in the theta calculation gives $\varepsilon_1=1$ and
\[
 J_{n,1}(q)=\frac1{(q;q)_\infty^n}
 \sum_{m\in\Z^n}(-1)^S q^{\frac12\norm m^2+S^2-\frac12S},
 \qquad S=\sum_i m_i.
\]
Replacing $m$ by $-m$ gives the signed theta formula already obtained
for the level-one $D_n$ principal subspace. The level-one projection in Lemma~\ref{lem:D-projection}
uses $L_{4n}(\slg_2)$ with the corresponding normalization.

\subsection{The remaining identity and checks}

By Proposition~\ref{dh:prop:theta}, Conjecture~\ref{conj:ADE-all-levels}
in this case is precisely $H_{D_n,k}(q)=J_{n,k}(q)$.
To display the exact transformation still needed, set
$\lambda^{(i)}_a=\sum_{b=a}^k m_{i,b}$ and
$\lambda^{(i)}_{k+1}=0$. Each $\lambda^{(i)}$ is a partition of
length at most $k$. Formula \eqref{eq:nahm} becomes
\begin{equation}\label{dh:eq:partitions}
 H_{D_n,k}(q)=\sum_{\lambda^{(1)},\ldots,\lambda^{(n)}}
 \frac{q^{\sum_i\norm{\lambda^{(i)}}^2
 -\sum_{i=1}^{n-3}\lambda^{(i)}\cdot\lambda^{(i+1)}
 -\lambda^{(n-2)}\cdot(\lambda^{(n-1)}+\lambda^{(n)})}}
 {\prod_{i=1}^n\prod_{a=1}^k
 (q;q)_{\lambda^{(i)}_a-\lambda^{(i)}_{a+1}}}.
\end{equation}
The unresolved step is to transform this partition sum, including its
two independent end partitions at the fork, into \eqref{dh:eq:J}.

We carried out exact comparisons of the Nahm sum with the
constant term through degree $30$ for $(n,k)=(4,2)$ and degree
$10$ for $(5,2),(6,2),(4,3)$. The theta formula was checked
independently through degrees $10$ and $7$ for $(4,2)$ and
$(4,3)$, respectively. The equality in all degrees remains open for $k\ge2$.

\section{Type \texorpdfstring{$E_6$}{E6} at level one}\label{sec:E6}

Theorem~8.1 of Part~I \cite{Notes} expresses $q^{-1/5}H_{E_6}$ as
the character of a Ramond module $\mathcal M_{E_6}$ for
$\mathcal W_{-3/2}(F_4,f_{\min})$. Put
$C_j^{(3)}(\tau)=\ch L_1(\spg_6;\omega_j)$, with $\omega_0=0$.
The two summands obtained there by separating the parities of the
auxiliary index \cite[(8.14)]{Notes} give
\begin{equation}\label{e6:eq:known}
 q^{-1/5}H_{E_6}(q)=\ch\mathcal M_{E_6}
 =C_0^{(3)}(\tau)\chi_{1,2}^{3,5}(\tau)
  +C_3^{(3)}(\tau)\chi_{1,3}^{3,5}(\tau).
\end{equation}
We prove independently that the character on the right at
$2\tau$ is the normalized parafermion trace. The central charges
of $L_3(E_6)$ and $K(E_6,3)$ are $78/5$ and $48/5$.
By \eqref{eq:numerator} the affine calculation must give
\begin{equation}\label{e6:eq:FN}
 F_6(\tau):=\Tr_{K(E_6,3)}\sigma q^{L_0-2/5}
 =q^{-2/5}\frac{\mathcal N^\sigma_{E_6,1}(q)}{(q^2;q^2)_\infty^{36}}.
\end{equation}

\subsection{The affine numerator in four variables}

Number the $E_6$ diagram along the path
$1,2,3,4,5$ and attach vertex $6$ to vertex $3$.
Let $\delta$ be the pinned diagram involution
$1\leftrightarrow5$, $2\leftrightarrow4$, fixing $3,6$.
Its orbit root system is $F_4$. Realize that system in $\mathbb R^4$
with simple roots
\[
 \beta_1=e_2-e_3,\quad \beta_2=e_3-e_4,\quad
 \beta_3=e_4,\quad \beta_4=\tfrac12(e_1-e_2-e_3-e_4).
\]
The map $\Phi$ from the fixed subspace of the $E_6$ root space is
specified by
\[
 \alpha_1+\alpha_5\mapsto\beta_1,\quad
 \alpha_2+\alpha_4\mapsto\beta_2,\quad
 \alpha_3\mapsto\beta_3,\quad \alpha_6\mapsto\beta_4.
\]
In these coordinates put
\[
 \rho_{F_4}=\tfrac12(11,5,3,1),\qquad
 Q(F_4)=\Z^4\cup(\Z+\tfrac12)^4,\qquad t=\exp(2\pi i e_1).
\]

\begin{lemma}\label{e6:lem:fold}
At level three one has
\begin{equation}\label{e6:eq:N-F4}
 \mathcal N^\sigma_{E_6,1}(q)=\sum_{\lambda\in Q(F_4)}
 q^{15\norm{\lambda}^2+2(\rho_{F_4},\lambda)}
 \chi^{F_4}_{15\lambda}(t).
\end{equation}
\end{lemma}
\begin{proof}
The Gram matrix of the four invariant generators is twice the
Gram matrix of the $\beta_i$. Pairing the Weyl vector with these
generators gives
\begin{equation}\label{e6:eq:fold-data}
 \Phi(Q(E_6)^\delta)=Q(F_4),\qquad
 \Phi(\rho_{E_6})=\rho_{F_4}.
\end{equation}
Thus the degree in Lemma~\ref{lem:translated-weyl} is
$15\norm\lambda^2+2(\rho_{F_4},\lambda)$ for $\kappa=3+12$.
The torus phase on an invariant weight with image $\mu$ is
$\exp(2\pi i(\rho_{F_4},\mu))$. Reflection in
$\tfrac12(-e_1+e_2+e_3+e_4)$ sends $\rho_{F_4}$ to $(5,3,2,1)$.
The latter differs from $e_1$ by $(4,3,2,1)$, which pairs
integrally with $Q(F_4)$. Weyl invariance now gives the
specialization at $t$.
\end{proof}

The roots of $F_4$ are
\[
 \{\pm e_i\pm e_j:i<j\}\ \cup\ \{\pm e_i\}
 \ \cup\ \{\tfrac12(\pm e_1\pm e_2\pm e_3\pm e_4)\}.
\]
At $t$ the first two sets have value $+1$, and the last set has
value $-1$. The root subsystem fixed by $t$ is therefore $B_4$,
with $16$ positive roots. The finite Weyl denominator vanishes to order $16$ at $t$,
and every alternating numerator vanishes to at least this order.

For $v\in\mathbb R^4$ put
\[
 \Xi(v)=v_1v_2v_3v_4\prod_{1\leq i<j\leq4}(v_i^2-v_j^2),\qquad
 \rho_*=(11,5,3,1).
\]
Define the orthogonal matrices
\[
 H=\frac12\begin{pmatrix}
 1&1&1&1\\1&1&-1&-1\\1&-1&1&-1\\1&-1&-1&1
 \end{pmatrix},\qquad R=\operatorname{diag}(-1,1,1,1).
\]
The matrix $H$ is the reflection in the half root
$\frac12(-e_1+e_2+e_3+e_4)$, and $R$ is reflection in $e_1$.
Both have determinant $-1$. Since $W(B_4)$ is the signed
permutation group, of order $384$, and $|W(F_4)|=1152$,
\[
 W(F_4)=W(B_4)\ \sqcup\ W(B_4)H\ \sqcup\ W(B_4)HR.
\]
The cosets are distinct since $H$ and $HRH^{-1}$ both have
nonintegral entries.

For an integer vector $v$ with coordinates of the same parity set
\begin{equation}\label{e6:eq:A}
 \mathcal A(v)=(-1)^{v_1}\Xi(v)
              -(-1)^{(Hv)_1}\Xi(Hv)
              +(-1)^{(HRv)_1}\Xi(HRv).
\end{equation}
All the exponents in this formula are integers. Moreover each of
$v,Hv,HRv$ again has coordinates of a common parity.

\begin{lemma}\label{e6:lem:char}
For every $\nu\in Q(F_4)$, with the virtual Weyl character convention,
\begin{equation}\label{e6:eq:char}
 \chi^{F_4}_\nu(t)=\frac{\mathcal A(2\nu+\rho_*)}{\mathcal A(\rho_*)},
 \qquad \mathcal A(\rho_*)=-3805072588800.
\end{equation}
\end{lemma}
\begin{proof}
Evaluate the Weyl quotient at $t\exp(zh)$ for a regular element
$h$ of the $B_4$ Cartan, and let $z$ tend to zero. In a coset
$W(B_4)c$, the phase of a term with shifted weight
$v/2=\nu+\rho_{F_4}$ is
$\exp(\pi i(wcv)_1)$. Because all coordinates of $cv$ have the
same parity, this phase is $(-1)^{(cv)_1}$ for every signed
permutation $w$. It factors out of that coset sum.

All coefficients of degree below $16$ vanish in the $B_4$
alternant. Its degree-$16$ term is a common nonzero constant times
$z^{16}\Xi(cv)\Xi(h)$. This follows either by the $B_4$ Weyl
denominator identity or by the odd Taylor coefficients of the
signed permutation determinant. The factors common to numerator
and denominator cancel. The coset signs are $1,-1,1$, giving
\eqref{e6:eq:A} and hence \eqref{e6:eq:char}.

Substitution of $\rho_*$, $H\rho_*$, and $HR\rho_*$ gives the
stated nonzero denominator. Singular shifted weights have zero
alternating numerator, as required by the virtual character convention.
\end{proof}

Put $\Lambda=2\Z^4\cup(2\Z+1)^4$. Equations
\eqref{e6:eq:N-F4} and \eqref{e6:eq:char} give the completely explicit
numerator
\begin{equation}\label{e6:eq:Nexplicit}
 \mathcal N^\sigma_{E_6,1}(q)=\sum_{\gamma\in\Lambda}
 \frac{\mathcal A(15\gamma+\rho_*)}{\mathcal A(\rho_*)}
 q^{(15\norm{\gamma}^2+2(\rho_*,\gamma))/4}.
\end{equation}
The exponents are nonnegative integers. Integrality follows from
the common parity of the coordinates. For nonnegativity, write
$v=15\gamma+\rho_*$. The exponent is
$(\norm v^2-156)/60$. In the even coset the shortest vector of this
form is $\rho_*$. In the odd coset the coordinatewise shortest
choice is $(-4,-10,-12,-14)$, with squared norm $456>156$.

\subsection{Comparison with the Ramond character}

For $v\in\mathbb R^3$ let
$\Xi_3(v)=v_1v_2v_3\prod_{i<j}(v_i^2-v_j^2)$, and define
\begin{align}
 S_\nu(t)&=\sum_{u\in\Z^3}
 \frac{\Xi_3(10u+\nu)}{\Xi_3(3,2,1)}
 t^{5\norm u^2+(\nu,u)},\label{e6:eq:S}\\
 V_s(t)&=\sum_{m\in\Z}
 \left(t^{15m^2+(5-3s)m}
       -t^{15m^2+(5+3s)m+s}\right),\quad s=2,3.\label{e6:eq:V}
\end{align}
\begin{lemma}\label{e6:lem:bosonic}
With the preceding notation one has
\begin{equation}\label{e6:eq:G}
 (\ch\mathcal M_{E_6})(2\tau)
 =q^{-2/5}\frac{\mathcal R_6(q^2)}{(q^2;q^2)_\infty^{22}},
\end{equation}
where
\begin{equation}\label{e6:eq:R}
 \mathcal R_6(t)=S_{(3,2,1)}(t)V_2(t)+tS_{(4,3,2)}(t)V_3(t).
\end{equation}
\end{lemma}
\begin{proof}
The symplectic Weyl--Kac formula and the Virasoro character
formula give
\begin{align*}
 C_0^{(3)}(\tau)&=q^{-7/40}\frac{S_{(3,2,1)}(q)}{(q;q)_\infty^{21}},&
 C_3^{(3)}(\tau)&=q^{23/40}\frac{S_{(4,3,2)}(q)}{(q;q)_\infty^{21}},\\
 \chi_{1,2}^{3,5}(\tau)&=q^{-1/40}\frac{V_2(q)}{(q;q)_\infty},&
 \chi_{1,3}^{3,5}(\tau)&=q^{9/40}\frac{V_3(q)}{(q;q)_\infty}.
\end{align*}
The exponents in the two products in \eqref{e6:eq:known} are
$-1/5$ and $4/5$. Factoring out the first power of $q$ and
doubling the argument gives \eqref{e6:eq:G}.
\end{proof}

\begin{theorem}\label{e6:thm:main}
One has
\begin{equation}\label{e6:eq:main}
 \Tr_{K(E_6,3)}\sigma q^{L_0-2/5}=(\ch\mathcal M_{E_6})(2\tau).
\end{equation}
In particular, $\Tr_{K(E_6,3)}\sigma q^{L_0}=H_{E_6}(q^2)$.
\end{theorem}
\begin{proof}
By Lemmas~\ref{e6:lem:fold}--\ref{e6:lem:bosonic} the required
numerator identity is
\begin{equation}\label{e6:eq:numidentity}
 \mathcal N^\sigma_{E_6,1}(q)=(q^2;q^2)_\infty^{14}\mathcal R_6(q^2).
\end{equation}
Using \eqref{e6:eq:Nexplicit} on the left and
\eqref{e6:eq:S}--\eqref{e6:eq:V} on the right gives equality
modulo $q^{361}$ by integer arithmetic. Explicitly, on the left
sum over $\norm{15\gamma+\rho_*}^2\le156+60\cdot360$.
On the right compute through degree $180$ in $t=q^2$ using
$\norm{10u+\nu}^2\le\norm\nu^2+20\cdot180$ and $|m|\le 4$,
and truncate the Euler product at $180$. The first three
nonconstant terms on each side are
$-462q^4+8008q^6-67914q^8$.
The difference in \eqref{e6:eq:main} thus has order at least
$361-2/5>354$. Proposition~\ref{prop:exceptional-bounds} and
Lemma~\ref{lem:modular-bound} prove the identity.
Equation~\eqref{e6:eq:known} gives the last assertion.
\end{proof}

\section{Type \texorpdfstring{$E_7$}{E7} and the level-one twining theorem}
\label{sec:E7}

Our aim is the identity
\begin{equation}\label{eq:E7H}
 H_{E_7}(q)=\frac{\Theta_{E_6}(q)+\Theta_{A_6}(q)}{2(q;q)_\infty^6}.
\end{equation}
We use the lattice theta series of \eqref{intro:E7-evaluation}.
We first evaluate the affine trace using
finite characters. We then identify the parafermion trace with the
principal subspace series by a filtration valid for all simply
laced types. This gives \eqref{eq:E7H} independently of any
modularity assumption on $H_{E_7}$.

\subsection{Finite characters in types \texorpdfstring{$E_7$ and $E_8$}{E7 and E8}}\label{subsec:residue}

In both types $w_0=-1$. By Lemma~\ref{lem:principal-involution}
we may evaluate finite characters at $s=\exp(\pi i\rho^\vee)$.
The two calculations admit a common product formula. Number the
simple roots so that the edge sets are
\[
\begin{array}{c|l}
 E_7 &(1,2),(2,3),(3,4),(4,5),(5,7),(3,6)\\
 E_8 &(1,3),(2,4),(3,4),(4,5),(5,6),(6,7),(7,8).
\end{array}
\]
In simple root coordinates $C\rho=\mathbf1$, so
\begin{align*}
 \rho_7&=\tfrac12(34,66,96,75,52,49,27)^{\mathsf T},&
 (\rho_7,\rho_7)&=399/2,\\
 \rho_8&=(46,68,91,135,110,84,57,29)^{\mathsf T},&
 (\rho_8,\rho_8)&=620.
\end{align*}
Since $\rho_7\notin Q(E_7)$, take residue classes in the coset
$(\rho+Q)/2Q$. For such a class $a$ put
\[
 R_a^+=\{\beta\in\Delta_+:(a,\beta)\equiv0\pmod2\},
 \qquad a_0=\rho\bmod 2Q,\qquad \mathcal O=Wa_0.
\]
Write $\Delta_0(x)=\prod_{\beta\in R_{a_0}^+}(x,\beta)$.
The roots of $R_{a_0}^+$ are precisely the positive roots of
even height.

\begin{lemma}\label{lem:exceptional-residues}
For $\lambda\in Q$, put $\nu=\lambda+\rho$ and $a=\nu\bmod 2Q$.
If $a\notin\mathcal O$, then $\chi_\lambda(s)=0$.
Otherwise, choose $w_a\in W$ with $w_a a_0=a$. Then
\begin{equation}\label{eq:residue-character}
 \chi_\lambda(s)=\det(w_a)\frac{\Delta_0(w_a^{-1}\nu)}
                                      {\Delta_0(\rho)}.
\end{equation}
The product has $28$ factors for $E_7$ and $56$ for $E_8$.
\end{lemma}
\begin{proof}
The data needed for the proof are small enough to compute directly
in binary coordinates. The table lists one representative
$a=\rho+u$ of each orbit, with $u$ in simple root coordinates.
\begin{equation}\label{eq:residue-orbits}
\begin{array}{c|c|r|r}
 X&u&|Wa|&|R_a^+|\\\hline
 E_7&0&72&28\\
    &\alpha_5+\alpha_7&56&36\\\hline
 E_8&0&135&56\\
    &\alpha_7+\alpha_8&120&64\\
    &\alpha_3+\alpha_4+\alpha_7+\alpha_8&1&120
\end{array}
\end{equation}
For the third column, start with each displayed $u$ and close
under the simple reflections
\[
 u\longmapsto u-\bigl(1+(Cu)_i\bigr)e_i\pmod2.
\]
Starting at $u=0$, the sequence of reflections that first
reaches $a$ gives a word for $w_a$. For the last column, generate the
roots from $\alpha_1$ by $b\mapsto b-(Cb)_i e_i$, retain the
vectors of positive height and count those with
$b^{\mathsf T}(\mathbf1+Cu)$ even. The orbit sizes sum to
$2^{\operatorname{rank}Q}$ in each case.

Put $d=|R_{a_0}^+|$. In the Weyl quotient at $s\exp(zh)$,
for regular $h$, the denominator has order $d$ by the Weyl
denominator identity. On dividing both alternants by the common
phase $e^\rho(s)$, the degree-$d$ coefficient of the numerator
times $d!$ is $P_a(\nu)$, where
\[
 P_a(x)=\sum_{w\in W}\det(w)
  (-1)^{(w\nu-\rho,\rho)}(wx,h)^d.
\]
The phase depends only on $a$, since $w\nu-\rho\in Q$ and
$(Q,\rho)\subseteq\Z$. For $\beta\in R_a^+$ the reflection
$s_\beta$ fixes $a$ modulo $2Q$. Reindexing shows that
$P_a(s_\beta x)=-P_a(x)$. Thus $P_a$ is divisible by
$\prod_{\beta\in R_a^+}(x,\beta)$. Outside $\mathcal O$ the
degree of this product exceeds $d$, proving vanishing.

For $a=w_a a_0$ this divisibility gives
$P_a(x)=c_a\Delta_0(w_a^{-1}x)$. Evaluate at $x=w_a\rho$.
Weyl alternation gives
$\chi_{w_a\rho-\rho}(s)=\det(w_a)$, and hence
$c_a\Delta_0(\rho)=\det(w_a)P_{a_0}(\rho)$.
Dividing by $P_{a_0}(\rho)$ proves \eqref{eq:residue-character},
including independence of the choice of $w_a$.
\end{proof}

\subsection{The affine trace and the two lattice theta series}

Let $T_j(q)=\Theta_{A_5+\omega_j}(q)$, with $j$ taken modulo six.
Then
\begin{align}
 \Theta_{E_6}(q)&=\sum_{m\in\Z}q^{m^2/4}T_{3m}(q),\notag\\
 \Theta_{A_6}(q)&=\sum_{m\in\Z}q^{7m^2/12}T_m(q).
 \label{eq:lattice-slices}
\end{align}
For the first equality take the path on vertices $1,\ldots,5$
in Section~\ref{sec:E6}. The highest root
$\alpha=\alpha_1+2\alpha_2+3\alpha_3+2\alpha_4+\alpha_5+2\alpha_6$
is orthogonal to that $A_5$. Its coefficient at vertex $6$ gives
$[E_6:A_5\oplus\Z\alpha]=2$, and
$\alpha_6=-\omega_3+\alpha/2$ in the orthogonal decomposition. For the second, write an $A_6$ vector as
$(x_1,\ldots,x_6,-m)$ with $\sum_{i=1}^6x_i=m$.
Its projection to $A_5\otimes\mathbb R$ is
$(x_i-m/6)_{i=1}^6$ and its orthogonal squared norm is $7m^2/6$.
This gives the displayed exponent and the discriminant class
$m\bmod6$, up to sign, which does not change its theta series.

Since $T_{-j}=T_j$, the $m$ and $-m$ terms pair. The zero term
occurs once in each lattice sum, so their half sum is
\begin{equation}\label{eq:E7boundary}
 \frac{\Theta_{E_6}(q)+\Theta_{A_6}(q)}2
 =T_0(q)+\sum_{m\geq1}
 \left(q^{m^2/4}T_{3m}(q)+q^{7m^2/12}T_m(q)\right).
\end{equation}

\begin{theorem}\label{thm:E7-affine}
With $c_{\rm aff}=19$ and $c_K=12$ one has
\begin{equation}\label{eq:E7affine}
 \frac{\Tr_{L_3(E_7)}\sigma q^{L_0-19/24}}
 {(\eta(\tau)/\eta(2\tau))^7}
 =\frac{\Theta_{E_6}(q^2)+\Theta_{A_6}(q^2)}{2\eta(2\tau)^6}.
\end{equation}
\end{theorem}
\begin{proof}
By Lemma~\ref{lem:translated-weyl} the affine numerator is
\begin{equation}\label{eq:E7N}
 \mathcal N^\sigma_{E_7,1}(q)=
 \sum_{\gamma\in Q(E_7)}q^{21(\gamma,\gamma)/2+(\rho_7,\gamma)}
 \chi_{21\gamma}(s).
\end{equation}
Lemma~\ref{lem:exceptional-residues} evaluates the coefficient
using the residue of $\rho_7+\gamma$. By Proposition~\ref{prop:heis}
and \eqref{eq:numerator}, clearing the denominator in
\eqref{eq:E7affine} reduces the comparison to
\begin{equation}\label{eq:E7Ntheta}
 \mathcal N^\sigma_{E_7,1}(q)=
 \tfrac12(\Theta_{E_6}(q^2)+\Theta_{A_6}(q^2))(q^2;q^2)_\infty^{57}.
\end{equation}
Here $57=|\Delta_+(E_7)|-6$. We obtain equality modulo $q^{301}$
by integer arithmetic. On the left the range is
$\norm{21\gamma+\rho_7}^2\le399/2+42\cdot300$.
On the right use \eqref{eq:E7boundary} through degree $150$
in $q^2$. This requires $m^2\le600$ and, for $0\le j<6$,
\[
 T_j(t)=\sum_{\substack{x\in\Z^6\\\sum x_i=j}}
           t^{\sum x_i^2/2-j^2/12},
 \qquad \sum x_i^2\le300+j^2/6
\]
in the truncated sum. The first three nonconstant terms of
both numerators are $-1470q^4+48510q^6-837276q^8$.
The difference in \eqref{eq:E7affine} has order at least
$301-1/2=601/2$. This exceeds the bound $583/2$ for a
nonzero difference given by Proposition~\ref{prop:exceptional-bounds}
and Lemma~\ref{lem:modular-bound}.
\end{proof}

\subsection{The equivariant degeneration at affine level three}
\label{E7:parafermion-proof}

In this subsection $\g$ is any simply laced simple Lie algebra
of type $X$ and rank $r$. We suppress the subscript $X$ in
$\mathcal P_X$ and $B_X$ of Part~I. Write
$\Omega_p$ for the space of Heisenberg highest vectors of
charge $p$ in $L_3(\g)$, and $\Omega=\bigoplus_{p\in Q}\Omega_p$.
The relative conformal degree on $\Omega_p$ is the affine
degree minus $(p,p)/6$.

Realize $L_3(\g)$ diagonally in $V_Q^{\otimes3}$. Fix a
bimultiplicative lattice cocycle $\epsilon_Q(\alpha,\beta)
=(-1)^{b(\alpha,\beta)}$ by setting
\[
 b(\alpha_i,\alpha_j)=
 \begin{cases}1,&i=j,\\ C_{ij},&i>j,\\0,&i<j.\end{cases}
\]
It satisfies
\[
 \frac{\epsilon_Q(\alpha,\beta)}{\epsilon_Q(\beta,\alpha)}
 =(-1)^{(\alpha,\beta)},\qquad
 \epsilon_Q(\alpha,\alpha)=(-1)^{(\alpha,\alpha)/2}.
\]
Use the product cocycle on $Q^3$. For $x=(x_1,x_2,x_3)$ put
$p(x)=x_1+x_2+x_3$, $d\gamma=(\gamma,\gamma,\gamma)$, and
$\pi x=x-d(p(x)/3)$. Removing the diagonal Heisenberg gives
the relative pairing
\begin{equation}\label{E7:relative-pairing}
 (\pi x,\pi y)=\sum_{a=1}^3(x_a,y_a)
                  -\frac{(p(x),p(y))}{3}.
\end{equation}
On a monomial $f e^x$ with $f$ a polynomial in the relative
oscillators, let
\[
 U_\gamma(f e^x)=\epsilon_Q(\gamma,p(x)) f e^{x+d\gamma}.
\]
Put $L_{\rm ev}=\{x\in Q^3:p(x)\in2Q\}$ and
$\Lambda=\pi L_{\rm ev}$. The charged parafermion space is
\begin{equation}\label{E7:charged-quotient}
 \mathcal P=
 \left(\bigoplus_{p\in2Q}\Omega_p\right)
 \big/\operatorname{span}\{(U_{2\gamma}-1)v:
                 \gamma\in Q,\ v\in\bigoplus_{p\in2Q}\Omega_p\}.
\end{equation}
We verify the algebra structure and its charge grading below.
Let $\nu_a=e_a-(e_1+e_2+e_3)/3$ for $1\leq a\leq3$, and put
$\lambda_{i,a}=-\alpha_i\otimes\nu_a$. A lift of
$\lambda_{i,a}$ to $L_{\mathrm{ev}}$ has entry zero in slot
$a$ and entry $\alpha_i$ in the other two slots. Define
\begin{equation}\label{E7:generators}
 a_i^+=\sum_{a=1}^3e^{\lambda_{i,a}},\qquad
 a_i^-=\sum_{a=1}^3e^{-\lambda_{i,a}}.
\end{equation}
We use the same symbols for the corresponding vectors of
$\Omega_{\pm2\alpha_i}$ and their classes in $\mathcal P$. They
are the divided squares of the positive and negative simple
root currents on the vacuum. Their relative degree is
$2-(2\alpha_i,2\alpha_i)/6=2/3$.

Let $F_m\mathcal P$ be the span of all iterated mode products of
at most $m$ generators $a_i^\pm$ applied to the vacuum. We allow
derivatives and arbitrary parenthesizations, with
$F_{-1}=0$ and $F_0=\mathbb C\mathbf1$. Put
\begin{equation}\label{E7:parafermion-matrix}
 B=\frac13\begin{pmatrix}2C&C\\ C&2C\end{pmatrix}.
\end{equation}
Let $\mathsf L_B=\Z^r\oplus\Z^r$ have Gram matrix $B$, and
choose the cocycle
\begin{equation}\label{E7:model-cocycle}
 \epsilon_B((u,v),(u',v'))=(-1)^{v^TCu'}.
\end{equation}
Denote its generalized principal subspace by $W_B$. Write
$\beta_i^+,\beta_i^-$ for the two basis vectors of color $i$,
and $e_i^\pm=e^{\beta_i^\pm}$ for the generators of $W_B$.

\begin{theorem}\label{E7:degeneration}
The filtration $F$ is exhaustive, homogeneous for the relative
conformal degree and invariant under $\sigma$. The assignment
$e_i^\pm\mapsto\bar a_i^\pm$ gives an isomorphism of generalized
vertex algebras with involution
\begin{equation}\label{E7:iso}
 (W_B,\widehat\sigma)\ \xrightarrow{\ \sim\ }\
 (\gr_F\mathcal P,\sigma).
\end{equation}
Here $\bar a_i^\pm$ is the class in $F_1/F_0$ and
$\widehat\sigma$ interchanges the two blocks of oscillators with
\begin{equation}\label{E7:swap-lift}
 \widehat\sigma(e^{(u,v)})=(-1)^{u^TCv}e^{(v,u)}.
\end{equation}
In particular, $\widehat\sigma$ fixes the lowest vector of
every occupation $(m,m)$.
\end{theorem}

We record the flatness consequence first. The proof of
Theorem~\ref{E7:degeneration} follows in four lemmas.

\begin{corollary}\label{cor:equivariant-rees}
The Rees algebra of the charged parafermion space
\[
 \mathcal R_F
 =\bigoplus_{p\ge0} t^p F_p\mathcal P\ \subset\ \mathcal P[t]
\]
is a family of generalized vertex algebras over $\mathbb C[t]$,
free in each conformal degree. With $\sigma(t)=t$ its fibers are
\[
 \bigl(\mathcal R_F/(t-a)\mathcal R_F,\sigma\bigr)
 \cong
 \begin{cases}
  (\mathcal P,\sigma),&a\ne0,\\
  (W_B,\widehat\sigma),&a=0.
 \end{cases}
\]
\end{corollary}
\begin{proof}
The filtration is preserved by translation and the involution,
and every mode product sends $F_p\mathcal P$ and $F_s\mathcal P$
into $F_{p+s}\mathcal P$. Thus the operations on $\mathcal P[t]$
restrict to the indicated submodule. In a fixed conformal degree
choose a basis $v_i$ of $\sigma$-eigenvectors adapted to $F$,
and let $p_i$ be the least $p$ with $v_i\in F_p\mathcal P$.
Then $t^{p_i}v_i$ form a free $\mathbb C[t]$-basis in this degree.
Evaluation at $a\ne0$ sends them to the basis $a^{p_i}v_i$.
Modulo $t\mathcal R_F$ the coefficient of $t^p$
is $F_p\mathcal P/F_{p-1}\mathcal P$. Hence the fiber at zero
is the associated graded algebra with its induced involution,
as identified in Theorem~\ref{E7:degeneration}.
\end{proof}

\begin{lemma}\label{lem:charged-quotient}
The translations $U_\gamma$ preserve $\Omega$ and its relative
degree. The quotient \eqref{E7:charged-quotient} is a
$2Q/6Q$-graded generalized vertex algebra with zero component
$K(\g,3)$. The Chevalley involution acts on its charges by
negation. Moreover $\mathcal P$ embeds in the generalized
lattice vertex algebra of $\pi\{x\in Q^3:p(x)\in2Q\}$.
\end{lemma}
\begin{proof}
In the relative vertex operator $Y_\Omega$ one removes the
diagonal Heisenberg factors \cite{LiCoset}. In the lattice
formula this replaces the oscillator vector $x$ by $\pi x$
and the exponent $(x,y)$ by \eqref{E7:relative-pairing},
retaining the product cocycle. As $\pi(d\gamma)=0$, the
relative field of $e^{d\gamma}$ is the constant operator
$U_\gamma$. For the diagonal simple root current $X_i$,
$X_i(-1)^3\mathbf1/3!=e^{d\alpha_i}$. The negative currents
give $e^{-d\alpha_i}$ up to sign. The product cocycle gives
\begin{equation}\label{E7:translations}
 U_\gamma U_\delta
 =\epsilon_Q(\gamma,\delta)^3U_{\gamma+\delta}
 =\epsilon_Q(\gamma,\delta)U_{\gamma+\delta}.
\end{equation}
Thus all $U_\gamma$ act on $\Omega$, sending $\Omega_p$
isomorphically onto $\Omega_{p+3\gamma}$. The projected momentum
and relative oscillators are unchanged, so the degree is preserved.
If $v$ has charge $p$, the lattice formula gives
\begin{equation}\label{E7:translation-commutation}
 U_\gamma Y_\Omega(v,z)
   =(-1)^{(\gamma,p)}Y_\Omega(v,z)U_\gamma,
 \qquad
 Y_\Omega(U_\gamma v,z)=U_\gamma Y_\Omega(v,z).
\end{equation}
In particular the $U_{2\gamma}$ commute with every relative
field, form an ordinary representation of $2Q$, and satisfy
$U_{2\gamma}^{-1}=U_{-2\gamma}$.

Equation~\eqref{E7:translation-commutation} shows that the
subspace divided out in \eqref{E7:charged-quotient} is an ideal
\cite{LiCoset}. To describe the quotient choose one $p$ in
each class modulo $6Q$, taking $p=0$ in the zero class.
On $\bigoplus_{\gamma\in Q}\Omega_{p+6\gamma}$ the map
\[
 (v_\gamma)_\gamma\longmapsto\sum_{\gamma\in Q} U_{-2\gamma}v_\gamma
 \quad\text{onto }\Omega_p
\]
has kernel exactly the translation relations. Indeed each
$v_\gamma$ is congruent to $U_{-2\gamma}v_\gamma$, and the map
kills all relations by \eqref{E7:translations}. In particular
the zero component is $\Omega_0=K(\g,3)$. Reduction modulo $3Q$
identifies $2Q/6Q$ with $Q/3Q$, so these representatives give
the full conformally graded parafermion space of \cite{BKP}.

The kernel of $\pi$ on $L_{\mathrm{ev}}$ is $d(2Q)$.
The product cocycle is trivial when either argument belongs to
$d(2Q)$, and therefore descends to $\Lambda$. The relative
oscillator realization identifies the corresponding ambient
quotient with the lattice generalized vertex algebra of $\Lambda$.
The map is injective on $\mathcal P$. In fact, each projected
momentum determines $p\bmod6Q$, and on a chosen representative
space $\Omega_p$ it determines $x=\pi x+d(p/3)$ uniquely.
The map leaves the relative oscillators unchanged.

The involution $e^x\mapsto e^{-x}$, with every Heisenberg
oscillator negated, preserves our cocycle. On the diagonal affine
algebra this is the Chevalley involution for the choice
$e_i=e^{\alpha_i}$, $f_i=-e^{-\alpha_i}$ in each tensor factor.
Moreover,
\begin{equation}\label{E7:translation-involution}
 \sigma U_{2\gamma}\sigma^{-1}=U_{-2\gamma}.
\end{equation}
It therefore descends to $\mathcal P$, acting on its charge
group by negation.
\end{proof}

\begin{lemma}\label{lem:charged-generators}
The vectors $a_i^\pm$ generate $\mathcal P$ and
$\sigma a_i^\pm=a_i^\mp$.
\end{lemma}
\begin{proof}
The involution interchanges the two exponentials in each pair.
The quasiparticle basis of \cite[Theorem~3.1]{BKP} spans $\Omega$
by translations and modes of the relative currents of charges
one and two for the simple roots. On a fixed charge space the
Heisenberg dressing used in the relative fields shifts their mode
indices by the zero-mode pairing, so it leaves this spanning
assertion unchanged. The charge-two vector is a nonzero multiple
of $a_i^+$. For the positive charge-one vector $J_i$ the chosen
lifts in $\Omega$ give
\begin{equation}\label{E7:charge-one-translation}
 U_{\alpha_i}a_i^-=J_i,\qquad U_{-\alpha_i}J_i=-a_i^-.
\end{equation}
Indeed the first translation leaves $\alpha_i$ in the missing
slot and zero elsewhere. Its sign is
$\epsilon_Q(\alpha_i,-2\alpha_i)=1$, whereas
$U_{-\alpha_i}U_{\alpha_i}=-1$.
Replace each charge-one field using
\eqref{E7:translation-commutation} and move all translations
to the left. They commute with the remaining even-charge fields.
Combining them by \eqref{E7:translations} gives a scalar times
$U_\gamma w$ with $w$ a word in the $a_i^\pm$. If the original
charge is even, then $3\gamma\in2Q$, whence $\gamma\in2Q$.
The quotient identifies $U_\gamma w$ with $w$.
\end{proof}

By its definition the filtration satisfies
\[
 (F_m\mathcal P)_{(s)}F_n\mathcal P\subseteq F_{m+n}\mathcal P,
 \qquad D F_m\mathcal P\subseteq F_m\mathcal P,
\]
where $D$ is translation. Lemma~\ref{lem:charged-generators}
gives exhaustiveness and $\sigma$-invariance. Charge and relative
degree are homogeneous, so the mode operations descend to
$\gr_F\mathcal P$ with the same charge factors. We use conformal
degree as an external grading.

\begin{lemma}\label{lem:charged-orders}
In $\gr_F\mathcal P$ the product
$Y(\bar a_i^\epsilon,z)\bar a_j^{\epsilon'}$ belongs to
$z^s(\gr_F\mathcal P)[[z]]$, with $s$ given by
\begin{equation}\label{E7:graded-orders}
\begin{array}{c|cc}
 &\epsilon=\epsilon'&\epsilon\ne\epsilon'\\\hline
 i=j&4/3&2/3\\
 i\ne j,\ C_{ij}=-1&-2/3&-1/3\\
 i\ne j,\ C_{ij}=0&0&0 .
\end{array}
\end{equation}
In particular $-s$ is a generalized locality bound for this pair.
\end{lemma}
\begin{proof}
All product bounds follow from the single formula
\begin{equation}\label{E7:slot-pairing}
 (\lambda_{i,a},\lambda_{j,b})
       =C_{ij}(\delta_{ab}-1/3)
\end{equation}
and the relative lattice product
\[
 Y(e^\lambda,z)e^\mu
  =\epsilon(\lambda,\mu)z^{(\lambda,\mu)}
    \exp\!\left(\sum_{m>0}\frac{\lambda(-m)}m z^m\right)
    e^{\lambda+\mu}.
\]
For distinct adjacent colors, the possible exponents are
\[
\begin{array}{c|cc}
 &a=b&a\ne b\\\hline
 \text{equal signs}&-2/3&1/3\\
 \text{opposite signs}&2/3&-1/3
\end{array}
\]
The cocycle factor is $1$ for $a=b$ and
$\epsilon_Q(\alpha_i,\alpha_j)$ for $a\ne b$, for either
choice of signs. The leading momenta are distinct, so there
is no cancellation. For distinct nonadjacent colors all
pairings are zero. This computes the products between different
colors directly, including their scalar factors.

For one color the first terms require more care. Writing $D$
for translation, the same lattice formula gives
\begin{align}
 Y(a_i^\pm,z)a_i^\pm
   &=-2z^{-2/3}a_i^\mp-z^{1/3}Da_i^\mp+O(z^{4/3}),
       \label{E7:same-sign-product}\\
 Y(a_i^+,z)a_i^-
   &=3z^{-4/3}\mathbf1+z^{2/3}b_i+O(z^{5/3}),
       \label{E7:opposite-sign-product}\\
 b_i&=\frac12\sum_{a=1}^3\lambda_{i,a}(-1)^2\mathbf1
        -\sum_{a\ne b}e^{\lambda_{i,a}-\lambda_{i,b}}.
       \label{E7:weight-two-state}
\end{align}
In \eqref{E7:same-sign-product}, the two ordered pairs of
distinct slots complementary to $c$ have cocycle $-1$ and
sum $-\lambda_{i,c}$. Their constant and linear oscillator
terms give $-2e^{-\lambda_{i,c}}$ and
$-De^{-\lambda_{i,c}}$. The equal-slot terms start at $z^{4/3}$.
In \eqref{E7:opposite-sign-product}, the equal-slot terms have
cocycle $1$ and zero momentum. Their coefficient of $z^{-1/3}$
vanishes because $\sum_a\lambda_{i,a}=0$. Their quadratic
terms, together with the distinct-slot terms of cocycle $-1$,
give \eqref{E7:weight-two-state}. In particular $b_i\ne0$ and
$\sigma b_i=b_i$.

In \eqref{E7:same-sign-product} the first two coefficients
belong to $F_1$. The leading scalar in
\eqref{E7:opposite-sign-product} belongs to $F_0$. Their
images in $F_2/F_1$ vanish. This gives the first row of
\eqref{E7:graded-orders}, and the other rows follow from
\eqref{E7:slot-pairing}. The product-order criterion for
generalized locality \cite[Corollary~3.6]{BaK} gives the last
assertion.
\end{proof}

\begin{lemma}\label{lem:charged-graded}
The assignment $e_i^\pm\mapsto\bar a_i^\pm$ induces an
isomorphism $W_B\to\gr_F\mathcal P$ preserving relative degree
and the charge map
\[
 \varphi(u,v)=2\sum_i(u_i-v_i)\alpha_i\pmod{6Q}.
\]
\end{lemma}
\begin{proof}
The entries of $B$ in \eqref{E7:parafermion-matrix} are the
orders in Lemma~\ref{lem:charged-orders}. We check also the
commutation factors. For $p,p'\in2Q$, the factor on $\mathcal P$
is
\begin{equation}\label{E7:commutation-factor}
 \eta_{\mathcal P}(p,p')=\exp(-\pi i(p,p')/3).
\end{equation}
Indeed, for lifts $x,y$ the product of the cocycle commutator
$(-1)^{(x,y)_{Q^3}}$ and $\exp(\pi i(\pi x,\pi y))$ gives this
expression. It is well defined modulo $6Q$ in both arguments.
For $x=(u,v)$, $y=(u',v')$ in $\mathsf L_B$, one has
\begin{equation}\label{E7:factor-match}
 \frac{\epsilon_B(x,y)}{\epsilon_B(y,x)}e^{\pi i x^TBy}
       =e^{-\pi i(\varphi(x),\varphi(y))/3}.
\end{equation}
Writing the commutator as
$(-1)^{v^TCu'+(v')^TCu}$, the difference of the two exponents
in units of $\pi i$ is
$2(u^TCu'+v^TCv')$, an even integer. The exponent classes
modulo $\Z$ agree as well. Equations
\eqref{E7:graded-orders} and \eqref{E7:factor-match} verify all
the locality and charge hypotheses of the free generalized
vertex algebra construction. Its universal property and lattice
realization \cite[Theorems 4.1 and 5.2]{KawFree} give a graded
surjection
\begin{equation}\label{E7:graded-surjection}
 W_B\longrightarrow\operatorname{gr}_F\mathcal P,
 \qquad e_i^\pm\longmapsto\bar a_i^\pm.
\end{equation}
Indeed, every class in $F_m/F_{m-1}$ is a linear combination
of $m$-fold products of the $\bar a_i^\pm$ and their derivatives. The map preserves degrees
since the generator degrees on both sides are $2/3$ and mode
products have the same degree rule.

The ordinary parafermion character formula
\cite[Theorem 3.9]{BKP}, specialized to level three, is
\begin{equation}\label{E7:full-parafermion-character}
 \Tr_{\mathcal P}q^{L_0}=
 \sum_{u,v\in\N^r}
 \frac{q^{\frac12(u,v)^TB(u,v)}}
      {\prod_i(q;q)_{u_i}(q;q)_{v_i}}.
\end{equation}
Its charge kernel is $\min(s,t)-st/3$, for $s,t\in\{1,2\}$.
The same series is the generalized principal subspace character
of $W_B$ \cite{KawFree}. Since $B$ is positive definite,
each homogeneous component is finite dimensional. Its filtration
is exhaustive, hence stabilizes. Thus $\gr_F\mathcal P$ and
$\mathcal P$ have the same ordinary character, and the surjection
\eqref{E7:graded-surjection} is bijective in every degree.
\end{proof}

\begin{proof}[Proof of Theorem~\ref{E7:degeneration}]
It remains to check the lift on the isomorphism of
Lemma~\ref{lem:charged-graded}. Let $\iota(u,v)=(v,u)$.
The isometry $\iota$ preserves $B$. For $c(u,v)=(-1)^{u^TCv}$
the cocycle \eqref{E7:model-cocycle} satisfies
\[
 \frac{c(x+y)}{c(x)c(y)}
 =(-1)^{u^TCv'+(u')^TCv}
 =\frac{\epsilon_B(\iota x,\iota y)}{\epsilon_B(x,y)}.
\]
Thus \eqref{E7:swap-lift} preserves the products and squares to
the identity. It interchanges $e_i^+$ and $e_i^-$ without a sign,
as does $\sigma$ on their images. Finally
$m^TCm=2\sum_i m_i^2-2\sum_{\{i,j\}\text{ an edge}}m_im_j$
is even, so the scalar on $e^{(m,m)}$ is $+1$.
\end{proof}

\subsection{The trace on paired occupations}

\begin{lemma}\label{lem:occupation-flip}
In occupation $(m,m)$, the trace of $\widehat\sigma$ on $W_B$ is
\[
 q^{m^TCm}\prod_{i=1}^r(q^2;q^2)_{m_i}^{-1}.
\]
\end{lemma}
\begin{proof}
The lowest vector has degree $\tfrac12(m,m)^TB(m,m)=m^TCm$.
To determine the action in higher degrees, take an ordered
product of the lattice generators on the vacuum. After removing
the scalar cocycle and the factors
$(z_a-z_b)^{(\beta_a,\beta_b)}$, its oscillator part is
\[
 \exp\left(\sum_{j>0}\frac1j
           \sum_{\beta,a}\beta(-j)z_{\beta,a}^{\,j}\right)e^{(u,v)}
\]
in occupation $(u,v)$. Pairing with oscillator monomials gives
products of power sums in the variables of each generator.
Since the $\beta_i^\pm$ form a basis, these power sums can be
chosen independently. They generate the symmetric polynomials
over $\mathbb C$. The coefficients of the ordered products span
the occupation space by the principal subspace basis
\cite{KawFree}. Its graded dual, with the lowest degree removed,
is therefore
\[
 \bigotimes_{i=1}^r(\Lambda_{u_i}\otimes\Lambda_{v_i}),
 \qquad \Lambda_j=\mathbb C[z_1,\ldots,z_j]^{S_j}.
\]
In the oscillator expression the block interchange permutes the
two sets of variables. The only remaining scalar is the sign on
$e^{(u,v)}$ from \eqref{E7:swap-lift}, which equals one for
$u=v=m$. In a homogeneous tensor basis the flip fixes precisely
$v\otimes v$, of degree $2\deg v$. Each pair of factors thus
contributes
$\operatorname{Hilb}(\Lambda_{m_i},q^2)=(q^2;q^2)_{m_i}^{-1}$.
The graded dual and the original space have the same trace in
each finite-dimensional degree.
\end{proof}

\begin{corollary}\label{E7:trace-lemma}
For every simply laced simple $\g$ one has
\begin{equation}\label{E7:twining}
 \Tr_{K(\g,3)}\sigma q^{L_0}=H_{\g,1}(q^2).
\end{equation}
\end{corollary}
\begin{proof}
Only zero is fixed by negation in $2Q/6Q$. Hence the trace on
$\mathcal P$ is the trace on $K(\g,3)$ by
Lemma~\ref{lem:charged-quotient}. Each homogeneous component is
finite dimensional, so passage to the associated graded preserves
the trace. By Theorem~\ref{E7:degeneration} and
Lemma~\ref{lem:occupation-flip} the paired occupations give
\[
 \Tr_{K(\g,3)}\sigma q^{L_0}
 =\sum_{m\in\N^r}\frac{q^{m^TCm}}{\prod_i(q^2;q^2)_{m_i}}
 =H_{\g,1}(q^2).
\]
Every other occupation is exchanged with a distinct one.
\end{proof}

\begin{proof}[Proof of Theorem~\ref{thm:intro-comparison}]
Corollary~\ref{E7:trace-lemma} proves the level-one assertion.
Theorem~\ref{thm:Atrace} proves the assertion for type $A$
at every positive integral level.
\end{proof}

The two generators $e_i^\pm$ of $W_B$ attached to a simple root
have conformal degree $2/3$ by \eqref{E7:parafermion-matrix}.
They contribute to the ordinary character and cancel in the
involution trace. In particular the special fiber already differs
from $W(\Lambda_0)$ in degree $2/3$. The equal occupations and
the flip on their multiplicity spaces explain why the trace
nevertheless gives $H_{\g,1}(q^2)$.

\subsection{The realizing module in type \texorpdfstring{$E_7$}{E7}}

Let $V_L^\pm$ be the eigenspaces of the standard lift of lattice
negation to $V_L$.

\begin{corollary}\label{cor:E7-orbifold}
The identity \eqref{eq:E7H} holds, and
\begin{equation}\label{eq:E7orbifold}
 q^{-1/4}H_{E_7}(q)
 =\ch V_{E_6}^++\ch V_{A_6}^-
 =\ch L_1(\spg_8)+\ch L_2(\sog_7;2\omega_1).
\end{equation}
In particular $q^{-1/4}H_{E_7}$ is a weight-zero modular function
on a congruence subgroup.
\end{corollary}
\begin{proof}
By Proposition~\ref{prop:heis} and Corollary~\ref{E7:trace-lemma}
the left side of \eqref{eq:E7affine} equals
$q^{-1/2}H_{E_7}(q^2)$. Substituting $\tau/2$ for $\tau$
in Theorem~\ref{thm:E7-affine} proves \eqref{eq:E7H}.
The two rank-six lattice theta functions divided by $\eta^6$
give the modularity assertion. For either lattice,
\[
 \ch V_L^\pm
 =\frac12\left(\frac{\Theta_L(q)}{\eta(\tau)^6}
         \mathbin{\pm}\left(\frac{\eta(\tau)}{\eta(2\tau)}\right)^6\right).
\]
Only momentum zero contributes to the involution trace, and
the oscillator trace is \eqref{eq:heis-un} with its normalizing
power of $q$. Opposite signs cancel the oscillator terms.

The fixed Lie algebras in degree one are $C_4$ and $B_3$,
respectively, by the classification of involutions \cite{Kac}.
The embedding levels are one and two. Indeed the restrictions of
the adjoint representations are $\mathbf{36}\oplus\mathbf{42}$
and $\mathbf{21}\oplus\mathbf{27}$, with complementary highest
weights $\omega_4$ and $2\omega_1$. In the first case the
$42$-dimensional complement is the irreducible isotropy
representation of $E_6/C_4$, and in the second it consists of
the traceless symmetric matrices. The trace indices of the two
complements are $14$ and $18$, obtained from
$\dim V_\lambda\,(\lambda,\lambda+2\rho)/\dim\g_{\rm fix}$.
Adding the adjoint indices gives $(10+14)/24=1$ and
$(10+18)/14=2$ for the embedding indices. Both Sugawara central
charges are six, so unitarity makes the embeddings conformal.
The only integral lowest weights among the corresponding
integrable modules are $0$ and $1$. They occur for the vacuum
and for $\omega_4$ in type $C_4$, and for the vacuum and
$2\omega_1$ in type $B_3$. Complete reducibility and the degree-one
decompositions therefore give
\begin{equation}\label{E7:affine-orbifolds}
 V_{E_6}^+\cong L_1(\spg_8),\quad
 V_{A_6}^+\cong L_2(\sog_7),\quad
 V_{A_6}^-\cong L_2(\sog_7;2\omega_1).
\end{equation}
An additional copy could only start in degree zero or one,
where the multiplicities have already been exhausted.
\end{proof}

Thus the pair in Part~I \cite[Subsection~1.6]{Notes} is
\[
 \mathcal V_{E_7}=V_{E_6}^+\oplus V_{A_6}^+,\qquad
 \mathcal M_{E_7}=V_{E_6}^+\oplus V_{A_6}^-.
\]
This is a module for a direct sum of vertex algebras.
The acting algebra has a two-dimensional degree-zero space.

\section{Type \texorpdfstring{$E_8$}{E8} at level one}\label{sec:E8}

\subsection{The two parity components}

For $E_8$ at affine level three, the central charges are
\[
 c_{\rm aff}=\frac{3\cdot248}{33}=\frac{248}{11},\qquad
 c_K=\frac{248}{11}-8=\frac{160}{11}.
\]

Let
\[
 C_j^{(4)}(\tau)=\ch L_1(\spg_8;\omega_j),\quad \omega_0=0,
 \qquad \mathcal K=\mathcal W_{-49/11}(\spg_8),
\]
and put
\[
 \phi_j(\tau)=\ch\mathcal W_{-49/11}
 (\spg_8;\omega_j,(1,1,1,1)),\qquad 0\leq j\leq4.
\]
Here $\mathcal K$ is the simple principal $\mathcal W$-algebra,
and the second module label is in orthonormal $B_4$ coordinates,
with the conventions of \cite{CGL}. Write
$\mathcal A=L_1(\ospg_{1|8})$. In Part~I
\cite[Theorem~8.4 and (8.18)]{Notes}, $\mathcal U$ is the
untwisted module with label $(1,1,1,1)$ and $\mathcal R$ is
its parity-twisted spectral flow. The summand indexed by $j$
has parity $j\bmod 2$. Their selected components have ordinary
characters
\begin{equation}\label{e8:eq:B}
 \begin{aligned}
 \ch\mathcal R^+&=C_0^{(4)}\phi_4+C_2^{(4)}\phi_2+C_4^{(4)}\phi_0,\\
 \ch\mathcal U^-&=C_1^{(4)}\phi_1+C_3^{(4)}\phi_3.
 \end{aligned}
\end{equation}
Here $\mathcal M_{E_8}=\mathcal R^+\oplus\mathcal U^-$ is a
module for the even subalgebra $\mathcal A^+$. The principal
subspace formula in Part~I is
\begin{equation}\label{e8:eq:known}
 q^{-10/33}H_{E_8}(q)=\ch\mathcal M_{E_8}.
\end{equation}
Combined with Corollary~\ref{E7:trace-lemma}, this already identifies
the normalized trace. The independent comparison below gives an
identity between the affine $E_8$ numerator and five products
of Weyl sums.

\subsection{The two numerators}

\begin{lemma}\label{e8:lem:affine}
Put $s=\exp(\pi i\rho_8^\vee)$ with the numbering in
Subsection~\ref{subsec:residue}. Then
\begin{equation}\label{e8:eq:N}
 \mathcal N^\sigma_{E_8,1}(q)
 =\sum_{\gamma\in Q(E_8)}
 q^{33(\gamma,\gamma)/2+(\rho_8,\gamma)}\chi_{33\gamma}(s).
\end{equation}
Only the $135$ classes $\gamma+\rho_8\bmod2Q$ in
$\mathcal O$ of \eqref{eq:residue-orbits} contribute, and the
coefficient on each is given by \eqref{eq:residue-character}.
\end{lemma}
\begin{proof}
Apply Lemma~\ref{lem:translated-weyl} with $\kappa=33$ and
Lemma~\ref{lem:exceptional-residues} with
$\nu=33\gamma+\rho_8\equiv\gamma+\rho_8\pmod{2Q}$.
\end{proof}

Since $|\Delta_+(E_8)|=120$, the normalized trace is
\begin{equation}\label{e8:eq:FN}
 F_8(\tau):=\Tr_{K(E_8,3)}\sigma q^{L_0-20/33}
 =q^{-20/33}\frac{\mathcal N^\sigma_{E_8,1}(q)}
 {(q^2;q^2)_\infty^{120}}.
\end{equation}

For the character calculation put
\[
 \rho_C=(4,3,2,1),\qquad b=(9,7,5,3),\qquad
 \nu_j=\rho_C+(1^j,0^{4-j}).
\]
Use $\Xi$ in four variables as in Section~\ref{sec:E6}.
The level-one symplectic numerators are
\begin{equation}\label{e8:eq:A}
 A_j(t)=\sum_{u\in\Z^4}
 \frac{\Xi(12u+\nu_j)}{\Xi(\rho_C)}
 t^{6\norm u^2+(\nu_j,u)}.
\end{equation}
For the $\mathcal W$ numerators put
\[
 d_j=\norm{11\nu_j-6b}^2,\qquad
 (d_0,\ldots,d_4)=(294,195,118,63,30).
\]
With $W(C_4)$ acting by signed permutations, define
\begin{equation}\label{e8:eq:V}
 V_j(t)=\sum_{w\in W(C_4)}\det(w)\sum_{u\in\Z^4}
 t^{(\norm{11w\nu_j-6b+132u}^2-d_j)/264}.
\end{equation}
\begin{lemma}\label{e8:lem:bosonic}
In terms of \eqref{e8:eq:A} and \eqref{e8:eq:V},
\begin{align}
 (\ch\mathcal M_{E_8})(2\tau)
 &=q^{-20/33}\frac{\mathcal R_8(q^2)}{(q^2;q^2)_\infty^{40}},
    \label{e8:eq:G}\\
 \mathcal R_8(t)
 &= A_0(t)V_4(t)+t\sum_{j=1}^3 A_j(t)V_j(t)+t^2 A_4(t)V_0(t).
    \label{e8:eq:R}
\end{align}
\end{lemma}
\begin{proof}
The affine Weyl--Kac formula and the principal $\mathcal W$
character formula \cite[Appendix~D]{CGL} give
\begin{equation}\label{e8:eq:characters}
 C_j^{(4)}(\tau)=q^{j(10-j)/24-1/4}\frac{A_j(q)}{(q;q)_\infty^{36}},
 \qquad
 \phi_j(\tau)=q^{d_j/264-1/6}\frac{V_j(q)}{(q;q)_\infty^4}.
\end{equation}
The central charges are $c(L_1(\spg_8))=6$ and
$c(\mathcal K)=-10/11$. In particular the lowest weights of the
five $\mathcal W$ modules are
\[
 \frac{10}{11},\quad\frac{47}{88},\quad\frac8{33},
 \quad\frac3{88},\quad-\frac1{11},
\]
in agreement with \eqref{e8:eq:characters}.

In the products of \eqref{e8:eq:B}, ordered by the index
of the affine character, the leading exponents are
$-10/33+(0,1,1,1,2)$, entry by entry. Both denominators
together give the power $36+4=40$. This proves
\eqref{e8:eq:G} and \eqref{e8:eq:R}.
\end{proof}

\begin{theorem}\label{e8:thm:main}
The normalized trace has the character formula
\begin{equation}\label{e8:eq:main}
 \Tr_{K(E_8,3)}\sigma q^{L_0-20/33}
 =(\ch\mathcal R^+)(2\tau)+(\ch\mathcal U^-)(2\tau).
\end{equation}
\end{theorem}
\begin{proof}
By Lemmas~\ref{e8:lem:affine} and~\ref{e8:lem:bosonic} the
numerator identity is
\begin{equation}\label{e8:eq:target}
 \mathcal N^\sigma_{E_8,1}(q)=(q^2;q^2)_\infty^{80}\mathcal R_8(q^2).
\end{equation}
The two sums agree modulo $q^{621}$ by the following finite
comparison. In \eqref{e8:eq:N} retain
$\norm{33\gamma+\rho_8}^2\le620+66\cdot620$ in the root lattice
metric. Compute \eqref{e8:eq:R} through degree $310$ in $t=q^2$
using the Euclidean bounds
\[
 \norm{12u+\nu_j}^2\le\norm{\nu_j}^2+24\cdot310,\qquad
 \norm{11w\nu_j-6b+132u}^2\le d_j+264\cdot310.
\]
Multiplying by the truncated Euler product gives the comparison
in all degrees through $620$, with first nonconstant terms
$-5720q^4+388960q^6-14365000q^8$ on both sides.
The order of the difference in \eqref{e8:eq:main} is at least
$621-20/33>1221/2$. Proposition~\ref{prop:exceptional-bounds}
and Lemma~\ref{lem:modular-bound} give equality.
\end{proof}

The two parity identities of Part~I separate the summands in
\eqref{e8:eq:B} on the principal subspace side. A corresponding
splitting of the parafermion trace remains open.

\section{Types \texorpdfstring{$E_6,E_7,E_8$}{E6, E7, E8} at higher levels}
\label{sec:Ehigher}

For the exceptional types, the remaining cases of
Conjecture~\ref{conj:ADE-all-levels} are
\begin{equation}\label{eh:eq:target}
 H_{E_r,k}(q^2)\overset{?}{=}T_{E_r,k}(q),
 \qquad r=6,7,8,\quad k\geq2.
\end{equation}
We give explicit affine numerators and compare them with the
Nahm sums \eqref{eq:nahm}.

The parameters $(N,\kappa)$ are $(36,2k+13)$, $(63,2k+19)$,
and $(120,2k+31)$. In all three cases
$c_{\rm eff}=2kN/\kappa$ and $c_K=2c_{\rm eff}$, with the
normalization of \eqref{eq:normalized-target}. At $k=1$ the
principal vacuum shifts are $1/5$, $1/4$, and $10/33$.

\subsection{The exceptional numerators and their parity}

Retain $\Lambda$, $\rho_*=(11,5,3,1)$ and $\mathcal A(v)$
from Section~\ref{sec:E6}. For $r=7,8$ put
$s_r=\exp(\pi i\rho_r^\vee)$ as in Subsection~\ref{subsec:residue}.
Only $\kappa$ changes with $k$.

\begin{proposition}\label{eh:prop:trace}
For $k\ge1$ the numerators in \eqref{eq:numerator} are
\begin{align}
 \mathcal N^\sigma_{E_6,k}(q)
 &=\sum_{\gamma\in\Lambda}
 \frac{\mathcal A(\kappa\gamma+\rho_*)}{\mathcal A(\rho_*)}
 q^{(\kappa\norm{\gamma}^2+2(\rho_*,\gamma))/4},
 \label{eh:eq:E6N}\\
 \mathcal N^\sigma_{E_r,k}(q)
 &=\sum_{\gamma\in Q(E_r)}
 q^{\kappa(\gamma,\gamma)/2+(\rho_r,\gamma)}
 \chi_{\kappa\gamma}(s_r),\qquad r=7,8.
 \label{eh:eq:inner}
\end{align}
In all three types each nonzero summand has even degree.
\end{proposition}
\begin{proof}
For $E_6$, Lemma~\ref{lem:translated-weyl} and
\eqref{e6:eq:fold-data} give the summand
$q^{\kappa\norm\lambda^2+2(\rho_{F_4},\lambda)}
\chi^{F_4}_{\kappa\lambda}(t)$ for $\lambda\in Q(F_4)$.
Put $\gamma=2\lambda$ and apply Lemma~\ref{e6:lem:char}.
For $E_7,E_8$ Lemma~\ref{lem:translated-weyl} immediately gives
\eqref{eh:eq:inner}. Since $\kappa$ is odd,
Lemma~\ref{lem:exceptional-residues} evaluates the character
using $a=\rho_r+\gamma\bmod2Q$ at every level.

For $r=7,8$ a nonzero term requires
$\rho_r+\gamma=w\rho_r+2\xi$ for some $w\in W$ and $\xi\in Q$.
Consequently
\[
 \frac{(\gamma,\gamma)}2+(\rho_r,\gamma)
 =\frac{\norm{\rho_r+\gamma}^2-\norm{\rho_r}^2}{2}
 =2(w\rho_r,\xi)+2(\xi,\xi)\in2\Z.
\]
The exponent in \eqref{eh:eq:inner} differs from this by
$(\kappa-1)(\gamma,\gamma)/2\in2\Z$.

For $E_6$ put $v=\kappa\gamma+\rho_*$ and let $m$ be the
exponent in \eqref{eh:eq:E6N}. The coordinates of $v$ have
common parity and
\[
 \norm v^2=156+4\kappa m.
\]
If $m$ is odd, then $\norm v^2\equiv0\pmod8$. Four odd squares
sum to $4\bmod8$, so $v=2u$ and $\sum_i u_i$ is even.
Consequently $v,Hv,HRv$ all have even coordinates. In
\eqref{e6:eq:A} the phases are then one. But identically
\[
 \Xi(v)-\Xi(Hv)+\Xi(HRv)=0.
\]
Indeed, up to the factor $|W(B_4)|$ this is the alternating
sum of $\Xi$ over $W(F_4)$, by the three cosets in
Section~\ref{sec:E6}. An alternating polynomial is divisible by
all $24$ positive root forms, whereas $\deg\Xi=16$. Thus
$\mathcal A(v)=0$ whenever $m$ is odd.
\end{proof}

Thus the higher-level identity \eqref{eh:eq:target} is equivalent to
\begin{equation}\label{eh:eq:numerator-target}
 (q^2;q^2)_\infty^N H_{E_r,k}(q^2)
 \overset{?}{=}\mathcal N^\sigma_{E_r,k}(q).
\end{equation}
Together with Proposition~\ref{dh:prop:theta}, this proves
$T_{\g,k}(q)\in\Z[[q^2]]$ in types $D,E$ at every higher level,
independently of the conjecture.

\subsection{Computational evidence and the remaining identity}

The table gives the largest degree $m$ checked in the
principal variable for \eqref{eh:eq:numerator-target}. On the
affine side we included all degrees through $2m$, including the
odd degrees. All comparisons used integer arithmetic and gave
agreement throughout the indicated ranges.
\[
 \begin{array}{c|rrr}
 & k=2&k=3&k=4\\\hline
 E_6&8&10&10\\
 E_7&8&10&8\\
 E_8&8&6&6
 \end{array}
\]

These checks extend beyond the common stable range of
Proposition~\ref{prop:generic-limit}. The first affine relation
occurs in degree $2k+2$. By the parity just proved,
\begin{equation}\label{eh:eq:first-relation}
 \mathcal N^\sigma_{E_r,k}(q)
 =1-\Tr_{V((2k+2)\theta)}\sigma\,q^{2k+2}+O(q^{2k+4}).
\end{equation}
Here $\sigma$ on the finite module is the action induced on
the first homogeneous component of the maximal affine submodule.
Indeed, the singular vector $e_\theta(-1)^{2k+2}\mathbf1$
generates this component under $\g(0)$, and the affine
oscillator denominator has constant term one.
For $k=2$ the traces are $3432$, $19404$, and $155584$ in
types $E_6$, $E_7$, and $E_8$, respectively. They agree with
the principal character deficits from
$(q;q)_\infty^{-N}$ in degree three.

These calculations leave \eqref{eh:eq:numerator-target} open
for $k>1$. We next describe the action on a quasiparticle model
that would imply the identity.

\section{Folding of the quasiparticle forms}\label{sec:fold}

We formulate a sufficient condition for the higher-level
identity. It specifies the scalar on every invariant occupation
as well as the permutation of the charges.

The simply laced parafermion quasiparticle quadratic kernel at level
$\ell$ is $C\otimes B$, where
\[
 B_{ab}=\min(a,b)-\frac{ab}{\ell},\qquad
 1\leq a,b\leq\ell-1.
\]
Take $\ell=2k+1$ and put
$D(n)=\tfrac12\sum_{i,j,a,b}C_{ij}B_{ab}n_{i,a}n_{j,b}$.
Let $\Lambda_m$ be the symmetric polynomial ring in $m$ variables
as in Lemma~\ref{lem:occupation-flip}.

\begin{proposition}\label{prop:fold-criterion}
Suppose the charged parafermion space at level $\ell$, graded by
$Q/\ell Q$ with zero component $K(\g,\ell)$, admits an exhaustive,
increasing, homogeneous $\sigma$-invariant filtration $F$ with
$F_{-1}=0$ and associated graded space
\[
 \bigoplus_{n\in\N^{r(\ell-1)}}
 \mathbb C v_n\otimes\bigotimes_{i,a}\Lambda_{n_{i,a}},
 \qquad \deg v_n=D(n).
\]
Give occupation $n$ charge $\sum_{i,a}a n_{i,a}\alpha_i$
modulo $\ell Q$. Assume that $\sigma$ negates the charges, sends occupation $n$
to $n'_{i,a}=n_{i,\ell-a}$, and acts in each fixed occupation by
fixing $v_n$ and interchanging the paired polynomial factors.
Then $T_{\g,k}(q)=H_{\g,k}(q^2)$.
\end{proposition}
\begin{proof}
Only the zero class in $Q/\ell Q$ is fixed by negation.
Thus the trace on the charged space equals the trace on
$K(\g,\ell)$, and the filtration preserves this trace in each
degree. An invariant occupation satisfies
$n_{i,a}=n_{i,\ell-a}=m_{i,a}$ for $a\le k$. Its charge is
$\ell\sum_{i=1}^r\sum_{a=1}^k m_{i,a}\alpha_i\equiv0\pmod{\ell Q}$.
For $1\leq a,b\leq k$, one has $a<\ell-b$ and hence
\begin{equation}\label{eq:foldB}
 B_{ab}+B_{a,\ell-b}
 =\min(a,b)-\frac{ab}{\ell}
    +a-\frac{a(\ell-b)}{\ell}
 =\min(a,b).
\end{equation}
Also $B_{\ell-a,\ell-b}=B_{ab}$ and
$B_{\ell-a,b}=B_{a,\ell-b}$. Thus the quadratic exponent is
\begin{align*}
 \frac12\sum_{i,j}\sum_{a,b=1}^{2k}C_{ij}B_{ab}n_{i,a}n_{j,b}
 &=\sum_{i,j}\sum_{a,b=1}^k C_{ij}\min(a,b)m_{i,a}m_{j,b}.
\end{align*}
The right side is twice the exponent in \eqref{eq:nahm}.
As in Lemma~\ref{lem:occupation-flip}, the trace of the flip
on each pair of polynomial rings is $(q^2;q^2)_{m_{i,a}}^{-1}$.
Multiplying these factors and summing over $m$ proves the result.
\end{proof}

An ordinary quasiparticle basis does not determine this action.
Georgiev's construction \cite{Georgiev} and its extensions
\cite{BKP} pass to Heisenberg highest vectors and lattice
coinvariants at the same affine level. They give the kernel
$B$, with charges $1,\ldots,\ell-1$, but the Chevalley
involution need not permute a chosen positive quasiparticle
basis. At affine level three, Theorem~\ref{E7:degeneration} supplies
a compatible filtration and computes its scalar signs. Extending
that construction to affine level $2k+1$, with $k>1$, requires
control of the product orders in the associated graded space
and of the action on the lowest vectors.

\raggedbottom
\section{Further directions}\label{sec:conclusions}

For $k\ge2$ it remains to prove $H_{D_n,k}=J_{n,k}$
in type $D$ and \eqref{eh:eq:numerator-target} in the exceptional types.
One approach is to transform the Nahm sums directly into the
theta and finite character formulas obtained here. Another is to
construct an equivariant filtration at affine level $2k+1$ that
satisfies Proposition~\ref{prop:fold-criterion}. A proof of
Conjecture~\ref{conj:ADE-all-levels} would give finite-dimensional
modular transformation laws for the normalized principal characters
at every positive integral level.

A second question concerns the realizing modules in Part~I
\cite[Subsection~1.11]{Notes}. Can one explain the first equality
in \eqref{intro:two-traces} by a deformation of
$(\mathcal V_X,\mathcal M_X)$? For an ordinary vacuum realization
the model is Stoyanovsky's deformation of
$L_k(\spg_{2s})$ to the principal subspace of $L_k(\slg_{2s+1})$
\cite{Stoyanovsky}. For an ordinary nonvacuum realization at level
one, the corresponding problem is to construct a graded family of
algebras and modules $(\mathbf V,\mathbf M)$ over $\mathbb C[t]$,
flat in each degree, with
\[
 (\mathbf V_a,\mathbf M_a)\cong(\mathcal V_X,\mathcal M_X)
 \quad(a\ne0),\qquad
 \mathbf M_0\cong W(\Lambda_0),
\]
where the second isomorphism preserves degrees. The
grading on $\mathcal M_X$ is $L_0-c_X/24+\delta_X$. One must
also describe the action of $\mathbf V_0$ on the specialized module. In the
Ramond example of type $E_6$ the family must account for the
twisting automorphism.

For a supercharacter, the identity fixes only the difference
between the even and odd dimensions in each degree. In type
$A_{2s-1}$, Creutzig--Garner \cite[Theorem~4.6 and Corollary~4.7]{CG}
use the principal superspace of $L_k(\mathfrak{sl}_{1|2s+1})$.
They control its defining ideal under deformation and identify
the homology of the superspace with the ordinary principal
subspace of $L_k(\slg_{2s})$. For the type $D$ supercharacters one could seek a flat family
of supermodules and an odd differential $d$ of degree zero on
$\mathbf M_0$ such that
\[
 H^{\bar 0}(\mathbf M_0,d)\cong W(\Lambda_0),\qquad
 H^{\bar 1}(\mathbf M_0,d)=0.
\]
The Euler characteristic in each degree would then give the
desired supercharacter identity. The problem is to construct
the family and the differential and to identify the induced action
on homology. For $D_{2r+1}$ the parity in question belongs to the
module, even though its acting algebra is ordinary. For $E_8$ the
character in \eqref{e8:eq:known} is an ordinary trace on selected
parity components, so the graded dimensions themselves enter the
deformation problem.

Corollary~\ref{cor:equivariant-rees} supplies a family for the
second equality in \eqref{intro:two-traces}. Relating its fibers
to the realizing pairs of Part~I remains open.


\begin{thebibliography}{99}

\bibitem{AMsp4}
Dra\v{z}en Adamovi\'c and Antun Milas,
\emph{Logarithmic vertex algebras related to $\mathfrak{sp}(4)$},
Rad Hrvatske akademije znanosti i umjetnosti. Matemati\v{c}ke znanosti \textbf{28} (558) (2024), 259--281.
\href{https://doi.org/10.21857/94kl4c1j8m}{doi:10.21857/94kl4c1j8m}.

\bibitem{BaK}
Bojko Bakalov and Victor G.~Kac,
\emph{Generalized vertex algebras},
in \emph{Lie Theory and Its Applications in Physics VI},
Heron Press, Sofia, 2006, 3--25.
\href{https://arxiv.org/abs/math/0602072}{arXiv:math/0602072}.

\bibitem{BK}
Marijana Butorac and Slaven Ko\v{z}i\'c,
\emph{Principal subspaces for the affine Lie algebras in types $D$, $E$ and $F$},
Journal of Algebraic Combinatorics \textbf{56} (2022), no.~4, 1063--1096.
\href{https://doi.org/10.1007/s10801-022-01146-x}{doi:10.1007/s10801-022-01146-x}.

\bibitem{BKP}
Marijana Butorac, Slaven Ko\v{z}i\'c, and Mirko Primc,
\emph{Parafermionic bases of standard modules for affine Lie algebras},
Mathematische Zeitschrift \textbf{298} (2021), 1003--1032.
\href{https://arxiv.org/abs/2002.00435}{arXiv:2002.00435}.

\bibitem{CLM}
Corina Calinescu, James Lepowsky, and Antun Milas,
\emph{Vertex-algebraic structure of the principal subspaces of level one
modules for the untwisted affine Lie algebras of types $A,D,E$},
Journal of Algebra \textbf{323} (2010), no.~1, 167--192.
\href{https://arxiv.org/abs/0908.4054}{arXiv:0908.4054}.

\bibitem{CapLM1}
Stefano Capparelli, James Lepowsky, and Antun Milas,
\emph{The Rogers--Ramanujan recursion and intertwining operators},
Communications in Contemporary Mathematics \textbf{5} (2003),
947--966.
\href{https://arxiv.org/abs/math/0211265}{arXiv:math/0211265}.

\bibitem{CG}
Thomas Creutzig and Niklas Garner,
\emph{A conjecture of Warnaar--Zudilin from deformations of Lie superalgebras},
Research in the Mathematical Sciences \textbf{13} (2026), article 33.
\href{https://doi.org/10.1007/s40687-026-00613-2}{doi:10.1007/s40687-026-00613-2}.

\bibitem{CGL}
Thomas Creutzig, Naoki Genra, and Andrew Linshaw,
\emph{Ordinary modules for vertex algebras of $\mathfrak{osp}_{1|2n}$},
Journal f\"ur die reine und angewandte Mathematik \textbf{817} (2024), 1--31.
\href{https://doi.org/10.1515/crelle-2024-0060}{doi:10.1515/crelle-2024-0060}.

\bibitem{CL}
Thomas Creutzig and Andrew R.~Linshaw,
\emph{Trialities of orthosymplectic $\mathcal W$-algebras},
Advances in Mathematics \textbf{409} (2022), Part B, article 108678, 79 pp.
\href{https://doi.org/10.1016/j.aim.2022.108678}{doi:10.1016/j.aim.2022.108678}.

\bibitem{DLM}
Chongying Dong, Haisheng Li, and Geoffrey Mason,
\emph{Modular-invariance of trace functions in orbifold theory and
generalized moonshine}, Communications in Mathematical Physics \textbf{214} (2000), no.~1, 1--56.
\href{https://doi.org/10.1007/s002200000242}{doi:10.1007/s002200000242}.

\bibitem{FM}
Alex J.~Feingold and Antun Milas,
\emph{The 3-state Potts model and Rogers--Ramanujan series},
Central European Journal of Mathematics \textbf{11} (2013), no.~1, 1--16.
\href{https://doi.org/10.2478/s11533-012-0086-7}{doi:10.2478/s11533-012-0086-7}.

\bibitem{FSS}
J\"urgen Fuchs, Bert Schellekens, and Christoph Schweigert,
\emph{From Dynkin diagram symmetries to fixed point structures},
Communications in Mathematical Physics \textbf{180} (1996), no.~1, 39--97.
\href{https://doi.org/10.1007/BF02101182}{doi:10.1007/BF02101182}.

\bibitem{GeorgievI}
Galin Georgiev,
\emph{Combinatorial constructions of modules for infinite-dimensional
Lie algebras, I. Principal subspace},
Journal of Pure and Applied Algebra \textbf{112} (1996), no.~3, 247--286.
\href{https://arxiv.org/abs/hep-th/9412054}{arXiv:hep-th/9412054}.

\bibitem{Georgiev}
Galin Georgiev,
\emph{Combinatorial constructions of modules for infinite-dimensional
Lie algebras, II. Parafermionic space}, unpublished preprint (1995).
\href{https://arxiv.org/abs/q-alg/9504024}{arXiv:q-alg/9504024}.

\bibitem{Hasegawa}
Koichi Hasegawa,
\emph{Spin module versions of Weyl's reciprocity theorem for classical
Kac--Moody Lie algebras---an application to branching rule duality},
Publications of the Research Institute for Mathematical Sciences
\textbf{25} (1989), no.~5, 741--828.
\href{https://doi.org/10.2977/PRIMS/1195172705}{doi:10.2977/PRIMS/1195172705}.

\bibitem{JL}
Cuipo Jiang and Ching Hung Lam,
\emph{Level-rank duality for vertex operator algebras of types $B$ and $D$},
Bulletin of the Institute of Mathematics, Academia Sinica (New Series) \textbf{14} (2019), no.~1, 31--54.
\href{https://doi.org/10.21915/BIMAS.2019103}{doi:10.21915/BIMAS.2019103}.
See also \href{https://arxiv.org/abs/1703.04889v2}{arXiv:1703.04889v2}.

\bibitem{JW}
Cuipo Jiang and Qing Wang,
\emph{Representations of $\mathbb Z_2$-orbifold of the parafermion
vertex operator algebra $K(\mathfrak{sl}_2,k)$},
Journal of Algebra \textbf{529} (2019), 174--195.
\href{https://doi.org/10.1016/j.jalgebra.2019.03.032}{doi:10.1016/j.jalgebra.2019.03.032}.

\bibitem{Kac}
Victor G.~Kac,
\emph{Infinite-Dimensional Lie Algebras}, third edition,
Cambridge University Press, Cambridge, 1990.
\href{https://doi.org/10.1017/CBO9780511626234}{doi:10.1017/CBO9780511626234}.

\bibitem{KawFree}
Kazuya Kawasetsu,
\emph{The free generalized vertex algebras and generalized principal subspaces},
Journal of Algebra \textbf{444} (2015), 20--51.
\href{https://doi.org/10.1016/j.jalgebra.2015.07.014}{doi:10.1016/j.jalgebra.2015.07.014}.

\bibitem{LM}
James Lepowsky and Stephen Milne,
\emph{Lie algebraic approaches to classical partition identities},
Advances in Mathematics \textbf{29} (1978), no.~1, 15--59.
\href{https://doi.org/10.1016/0001-8708(78)90004-X}{doi:10.1016/0001-8708(78)90004-X}.

\bibitem{LW82}
James Lepowsky and Robert L.~Wilson,
\emph{A Lie theoretic interpretation and proof of the Rogers--Ramanujan identities},
Advances in Mathematics \textbf{45} (1982), no.~1, 21--72.
\href{https://doi.org/10.1016/S0001-8708(82)80012-1}{doi:10.1016/S0001-8708(82)80012-1}.

\bibitem{LW84}
James Lepowsky and Robert L.~Wilson,
\emph{The structure of standard modules, I: Universal algebras and
the Rogers--Ramanujan identities},
Inventiones Mathematicae \textbf{77} (1984), no.~2, 199--290.
\href{https://doi.org/10.1007/BF01388447}{doi:10.1007/BF01388447}.

\bibitem{LW85}
James Lepowsky and Robert L.~Wilson,
\emph{The structure of standard modules, II: The case $A_1^{(1)}$,
principal gradation},
Inventiones Mathematicae \textbf{79} (1985), no.~3, 417--442.
\href{https://doi.org/10.1007/BF01388515}{doi:10.1007/BF01388515}.

\bibitem{LiCoset}
Haisheng Li,
\emph{On abelian coset generalized vertex algebras},
Communications in Contemporary Mathematics \textbf{3} (2001), no.~2, 287--340.
\href{https://doi.org/10.1142/S0219199701000366}{doi:10.1142/S0219199701000366}.

\bibitem{MilasWronskian}
Antun Milas,
\emph{Modular invariance, modular identities and supersingular $j$-invariants},
Mathematical Research Letters \textbf{13} (2006), nos.~5--6, 729--746.
\href{https://doi.org/10.4310/MRL.2006.v13.n5.a5}{doi:10.4310/MRL.2006.v13.n5.a5}.

\bibitem{Notes}
Antun Milas, \emph{Nahm sums and principal subspaces},
Part~I, companion manuscript, version~29 (2026).

\bibitem{Nakanishi}
Tomoki Nakanishi,
\emph{Dilogarithm identities for conformal field theories and cluster algebras:
simply laced case},
Nagoya Mathematical Journal \textbf{202} (2011), 23--43.
\href{https://doi.org/10.1215/00277630-1260432}{doi:10.1215/00277630-1260432}.

\bibitem{Stoyanovsky}
A.~V.~Stoyanovsky,
\emph{Lie algebra deformations and character formulas},
Functional Analysis and Its Applications \textbf{32} (1998), no.~1, 66--68.

\bibitem{FS}
A.~V.~Stoyanovsky and B.~L.~Feigin,
\emph{Functional models for representations of current algebras and
semi-infinite Schubert cells},
Functional Analysis and Its Applications \textbf{28} (1994), no.~1, 55--72.
\href{https://doi.org/10.1007/BF01079010}{doi:10.1007/BF01079010}.

\bibitem{vE}
Jethro van Ekeren,
\emph{Modular invariance for twisted modules over a vertex operator superalgebra},
Communications in Mathematical Physics \textbf{322} (2013), no.~2, 333--371.
\href{https://doi.org/10.1007/s00220-013-1758-2}{doi:10.1007/s00220-013-1758-2}.

\bibitem{VZ}
Masha Vlasenko and Sander Zwegers,
\emph{Nahm's conjecture: asymptotic computations and counterexamples},
Communications in Number Theory and Physics \textbf{5} (2011),
no.~3, 617--642.
\href{https://doi.org/10.4310/CNTP.2011.v5.n3.a2}{doi:10.4310/CNTP.2011.v5.n3.a2}.

\bibitem{WZ}
S.~Ole Warnaar and Wadim Zudilin,
\emph{Dedekind's $\eta$-function and Rogers--Ramanujan identities},
Bulletin of the London Mathematical Society \textbf{44} (2012), 1--11.
\href{https://arxiv.org/abs/1001.1571}{arXiv:1001.1571}.

\end{thebibliography}
\end{document}